%% file: elasticity_hx_paper.tex
\documentclass{amsart}
\usepackage{mathtools}

\input{./doc_options.tex}
\input{macros.tex}

\usepackage{amsaddr}
\usepackage{enumitem}
\usepackage{booktabs}
\usepackage{multirow}
\usepackage{siunitx}

\newcommand{\strong}[1]{\textbf{#1}}

\newcommand{\RM}{\mathbb{RM}}
\newcommand{\JM}{\textnormal{JM}}
\newcommand{\ADG}{\textnormal{ADG}}
\newcommand{\AW}{\textnormal{AW}}
\newcommand{\AWred}{\textnormal{AW}_{\rm red}}
\newcommand{\HZ}{\textnormal{HZ}}
\newcommand{\HZZZ}{\textnormal{HZZZ}}
\newcommand{\HZZZred}{\textnormal{HZZZ}_{\rm red}}
\DeclareMathOperator{\hess}{hess}

\begin{document}
\title[HX preconditioners for planar elasticity]{HX preconditioners for symmetric-matrix-valued problems in $H(\dive)$ with applications to planar elasticity}

\author[Cartmell, Gopalakrishnan, and Pazner]{Addison Cartmell, Jay Gopalakrishnan, Will Pazner}
\address{
Fariborz Maseeh Department of Mathematics and Statistics,
Portland  State University,
Portland, OR}
\email{addison3@pdx.edu}

\begin{abstract}
	We describe and analyze a Hiptmair--Xu preconditioner for symmetric-matrix-valued problems in $H(\dive)$.
  The preconditioner uses symmetric-matrix-valued $H^1$-conforming and scalar $H^2$-conforming finite element spaces as auxiliary spaces.
  The construction is applicable to a wide range of elements, requiring only four mild assumptions that are satisfied by many elements in the literature, among them the Johnson--Mercier, Arnold--Douglas--Gupta, Arnold--Winther, Hu--Zhang, and Huang--Zhang--Zhou--Zhu elements.
  We use properties of the discrete elasticity complex to prove robustness of the preconditioner with respect to mesh size and mass-weighting parameter.
  A practical algorithm can be constructed by using multigrid approximations for the auxiliary space solvers.
  Numerical experiments corroborate the theoretical results.
  We demonstrate the effectiveness of the preconditioner on a linear elasticity problem in the Hellinger--Reissner formulation in the nearly incompressible regime.
\end{abstract}

\maketitle

\section{Introduction}

This paper is concerned with preconditioners for symmetric-matrix-valued problems in $H(\dive)$, which occur naturally in linear elasticity in the Hellinger--Reissner formulation and in stress formulations for the Stokes equations \cite{Reissner1950,AW_element,Carstensen2012}.
In these cases, the stress tensor is an element of the $H(\dive)$ space, and the displacement or velocity is in $L^2$.
There are a wide range of conforming finite element spaces that can be used to discretize these problems.
The resulting mixed discretizations for elasticity are attractive because they possess desirable robustness properties.
Specifically, in the case of elasticity, these methods are robust with respect to Poisson's ratio, and so do not suffer from volumetric locking \cite{AW_element,Brubeck2026}.
Preconditioners for the mixed elasticity and Stokes problems can be constructed, e.g.\ using the operator preconditioning framework \cite{mardal_winther}, using preconditioners for the $H(\dive)$ problems, the development of which is the focus of this paper.

The approach pursued in this work is that of the auxiliary space method \cite{fictitious_space_original,Xu1996}.
We construct a Hiptmair--Xu-type (HX) preconditioner \cite{HX}, using an $H^2$-conforming potential space, which maps into the $H(\dive)$ space via the Airy operator, as an auxiliary space, along with a symmetric-matrix-valued $H^1$-conforming space.
This construction is analogous to the original HX preconditioners for vector-valued problems in $H(\dive)$ and $H(\curl)$, which have been studied extensively, both theoretically and numerically \cite{HX,Kolev2009,Kolev2012}.
The auxiliary space construction is advantageous because the sizes of the auxiliary spaces are only a small fraction of the size of the original $H(\dive)$ space, and the construction of efficient multigrid methods for these spaces is well understood \cite{Yserentant1993,Bramble1995}.

Our analysis is based on exact sequence properties of the finite element spaces.
These spaces form a discrete elasticity complex.
Under a small number of mild assumptions on the finite element spaces, we can prove that the resulting preconditioned system is uniformly well-conditioned.
We demonstrate that the Johnson--Mercier, Arnold--Douglas--Gupta, Arnold--Winther, reduced Arnold--Winther, Hu--Zhang, Huang--Zhang--Zhou--Zhu, and reduced Huang--Zhang--Zhou--Zhu elements all satisfy these conditions, and so are amenable to our construction.
For each choice of stress element, there is a corresponding choice of $H^2$-conforming element for the potential space.

A number of other preconditioning approaches for these problems have been considered in the literature.
Wang and Pasciak studied overlapping Schwarz and multigrid preconditioners for symmetric-matrix-valued problems in $H(\dive)$ using the Arnold--Winther element \cite{Wang2005,Pasciak2006,Wang_dissertation}.
Chen, Hu, and Huang considered auxiliary space preconditioners for mixed elasticity using the Hu--Zhang element, using block-diagonal preconditioners with DG-type mesh-dependent norms for the displacement space \cite{chen_precond}.
Gong, Wu, and Xu developed multilevel solvers for the Schur complement arising from hybridization \cite{Gong2019}.
Aznaran, Farrell, and Kirby considered augmented Lagrangian preconditioning for mixed elasticity using the Arnold--Winther element \cite{Aznaran2022}.

The remainder of the paper is structured as follows.
In \Cref{sec:spaces}, we introduce the problem and finite element spaces, as well as state the assumptions required for the analysis of our preconditioner.
We demonstrate that the aforementioned finite element spaces satisfy these assumptions.
In \Cref{sec:precond}, we define the auxiliary space preconditioner, and analyze its convergence.
We prove a stable decomposition result in appropriately weighted norms, leading to uniform convergence, independent of mesh size and weighting coefficient.
In \Cref{sec:results}, we present comprehensive numerical results, corroborating the theoretical analysis of the preconditioner.
We demonstrate $h$-independent and parameter-independent convergence of the method, and study the use of practical multigrid methods for the auxiliary space solvers.
We also consider problems on unstructured grids with high contrast in the coefficients, which is not explicitly addressed by our theory.
We demonstrate robustness of the method in the nearly incompressible regime on a linear elasticity problem on a complex cantilever beam structure.
We end with conclusions in \Cref{sec:conclusions}.

\section{Model Problem and Discrete Spaces}
\label{sec:spaces}

We want to precondition finite element discretizations of the bilinear
form on the left-hand side of
\begin{equation}
  \label{eq:variational-problem}
  \beta (\sigma, \tau) + (\dive \sigma, \dive \tau) = (f, \tau), \qquad \tau \in H(\dive,\Omega;\S).
\end{equation}
Throughout, $\Omega \subset \R^2$ is a bounded, simply connected polygonal
domain, $\S$ denotes the space of symmetric $2\times 2$ matrices,
$(\cdot\,,\cdot)$ denotes the integral of an appropriate scalar product of its arguments over $\Omega$,
$\sigma\in H(\dive,\Omega;\S)$ the space of $\S$-valued fields on $\Omega$ whose row-wise divergence is in $L^2(\Omega)^2$,  and  $\beta>0$ and $f\in L^2(\Omega;\S)$ are given.
The algebraic symmetry constraint makes preconditioning~\eqref{eq:variational-problem}
more difficult than preconditioning the analogous vector-valued $H(\dive)$
problem.
The boundary value problem corresponding to~\eqref{eq:variational-problem} is
\begin{align*}
  \beta \sigma - \varepsilon(\dive \sigma) &= f \qquad\text{in $\Omega$}, \qquad
&  \dive \sigma &= 0 \qquad\text{on $\partial\Omega$},
\end{align*}
where $\varepsilon(u)=\tfrac12(\nabla u+(\nabla u)^T)$ is the symmetric gradient.
We define the $\beta$-weighted bilinear form
\begin{equation}
  \label{eq:a-beta}
  a_{\beta}(u,v) = \beta (u,v) + (\dives u, \dives v)
\end{equation}
and the induced norm
\[
  ||u||_{H(\dive),\beta}^2 = a_{\beta}(u,u).
\]

In what follows, $\Th$ will denote a shape-regular, quasi-uniform conforming triangulation of $\Omega$ with mesh size $h$.
We use the continuous spaces
\begin{align}
	\Sig = H(\dive, \Omega; \S), \qquad S = H^1(\Omega; \S), \qquad W = L^2(\Omega; \V), \qquad Q = H^2(\Omega),
\end{align}
where $\V = \R^2$,
and the Airy operator $\airys q = \begin{psmallmatrix} \del_{22} q & -\del_{12} q \\ -\del_{12} q & \del_{11} q \end{psmallmatrix}$. All these spaces, except $S$,  feature in the planar elasticity complex
\begin{equation}
  \label{exact-complex}
  \begin{tikzcd}
    0       \arrow{r}
    & \P_1(\Omega) \arrow{r}
    & Q \arrow{r}{\airy}
    & \Sigma \arrow{r}{\dive}
    & W \arrow{r} & 0,
  \end{tikzcd}
\end{equation}
which is exact since $\Omega$ is simply connected. Here and throughout
$\P_k(D)$ denotes polynomials of degree at most $k$ on a Euclidean domain~$D$.
In this section, we review some discrete $H(\dive;\S)$-conforming spaces $\Sigma_h$ from the literature and summarize properties essential for the arguments in subsequent sections:

\begin{enumerate}[label=\textup{{\bf{(A\arabic*)}}}, ref=\textup{(A\arabic*)}, leftmargin=*]
\item\label{A:exact} There are discrete spaces $Q_h \subs Q$ and $ W_h \subs  W$ such that the following sequence of discrete spaces forms an exact complex:
  \begin{equation}
    \label{discrete_exact}
    \begin{tikzcd}
      0       \arrow{r}
      & \P_1(\Omega) \arrow{r}
      & Q_h \arrow{r}{\airy}
      & \Sigma_h \arrow{r}{\dive}
      & W_h \arrow{r} & 0.
    \end{tikzcd}
  \end{equation}

\item\label{A:interp} There are linear operators $\Pi_\Sigma: S \to \Sigma_h$ and $\Pi_W: W \to W_h$ satisfying
	\begin{align}
		\dives \Pi_\Sigma s &= \Pi_W \dives s, \label{div_comm} \\
		\norm{\Pi_\Sigma s - s}_{L^2} &\lesssim h\norm{s}_{H^1}, \label{interp_approx} \\
		\norm{\Pi_W w}_{L^2} &\lesssim \norm{w}_{L^2}, \label{PiW_stable}
	\end{align}
	for all $s \in S$ and $w \in W$, and $\Pi_W w_h = w_h$ for all $w_h \in W_h$.
\item\label{A:linears} $\P_1(\Omega)  \subseteq Q_h$.
\item\label{A:inverse} $\norm{\sigma_h}_{H(\dive)} \lesssim h^{-1} \norm{\sigma_h}_{L^2}$ for all $\sigma_h \in \Sigma_h$.
\end{enumerate}
Throughout, $a\lesssim b$ means $a\leq Cb$ for a constant $C$
independent of $h$ and $\beta$.


These properties enable us to derive mesh uniformity of the
preconditioner in a subsequent section which is agnostic on what
specific finite elements are used  when constructing the preconditioner,
as long as they satisfy~\ref{A:exact}--\ref{A:inverse}. A list of
concrete finite elements for which they hold is in
Table~\ref{tab:elements}.  For each element we only specify local
spaces $\Sig(T)$, $Q(T)$ and $W(T)$ on $T \in \Th$.  The global spaces
are then always obtained as
\begin{equation}
  \label{global_spaces}
  \begin{aligned}
    \Sig_h &= \cl{\tau \in \Sig : \tau|_T \in \Sig(T) \text{ for all } T \in \Th},
    \\
    Q_h &= \cl{q \in Q : q|_T \in Q(T) \text{ for all } T \in \Th},
    \\
    W_h &= \cl{w \in W : w|_T \in W(T) \text{ for all } T \in \Th},
  \end{aligned}
\end{equation}
with one addition: when the degrees of freedom of $\Sig(T)$ include vertex values of the stress, or those of $Q(T)$ include vertex values of the Hessian
(as for the Arnold--Winther, Hu--Zhang, and HZZZ stresses and their Argyris-type or Bell potentials), these vertex values are also required to be single-valued.

The elements we consider are listed in \Cref{tab:elements}.
There, $\Th^A$ denotes the Alfeld refinement of $\Th$, obtained by connecting the barycenter of each $T \in \Th$ to its three vertices,
and $T^A$ is the set of the three resulting subtriangles of $T$.
For $D$ equal to $\Omega$, a triangle or an edge, and a finite-dimensional vector space $X$ (such as $\R$, $\V$ or $\S$),
$\P_k(D; X)$ denotes the space of $X$-valued polynomials of degree at most $k$ on $D$, and $\P_k(D) = \P_k(D; \R)$;
similarly, $\P_k(T^A; X)$ consists of functions whose restriction to each subtriangle $K \in T^A$ lies in $\P_k(K; X)$, with no continuity imposed.
We write $\RM = \cl{a + b(-x_2, x_1)^T : a \in \R^2, b \in \R}$ for the rigid displacements on $T$,
$n$ and $t$ for a unit normal and tangent of an edge $e$ of $T$,
$B_5(T) := \cl{q \in \P_5(T) : \del_n q|_e \in \P_3(e) \text{ for each edge } e}$,
and
\begin{align}
  \label{eq:aw}
  \Sig^{\AW}(T) &= \cl{\tau \in \P_3(T; \S) : \dives \tau \in \P_1(T; \V)}. \end{align}
We collect $\Sig^E(T)$ for various element names $E \in \{\AW, \HZZZ, \dots\}$ in Table~\ref{tab:elements}.

\begin{table}[ht]
  \centering
  \small

  \caption{Local spaces. The global spaces are given by \eqref{global_spaces}.}
	\label{tab:elements}

  \renewcommand{\arraystretch}{1.3}
  \begin{tabular}{@{}l|cll@{}}
    \toprule
    $E$
    & $\Sig^E(T)$
    & $W^E(T)$
    & $Q^E(T)$ \\
    \midrule
    $\JM_k$, $k\ge 1$\quad \hfill\tiny\cite{johnson_mercier_element,ADG_element}
    & $H(\dive, T; \S) \cap \P_k(T^A; \S)$
    & $\P_{k-1}(T^A; \V)$ & $C^1(T) \cap \P_{k+2}(T^A)$
    \\
    $\ADG_k$, $k\ge 2$\quad\hfill\tiny\cite{ADG_element, CCH_explicit}
    & $\P_k(T; \S) \oplus \Psi_k$
    & $\P_{k-1}(T; \V)$ & $\P_{k+2}(T) \oplus \Phi_{k+2}$
    \\
    $\AW$  \hfill\tiny\cite{AW_element}
    & defined in~\eqref{eq:aw} & $\P_1(T; \V)$ & $\P_5(T)$
    \\
    $\AWred$ \hfill\tiny\cite[Section~7]{AW_element}
    & $\cl{\tau \in \Sig^{\AW}(T) : \dives \tau \in \RM}$
    & $\RM$ & $\P_5(T)$
    \\
    $\HZ_k$, $k \ge 3$\quad\hfill\tiny\cite{HZ_triangle, HZ_element}
    & $\P_k(T; \S)$ & $\P_{k-1}(T; \V)$ & $\P_{k+2}(T)$
    \\
    $\HZZZ$ \hfill\tiny\cite{HZZZ_element} & $\cl{\tau \in \Sig^{\AW}(T) : t^T \tau n|_e \in \P_2(e)}$ & $\P_1(T; \V)$ & $B_5(T)$ \\
		$\HZZZred$ \hfill\tiny\cite{HZZZ_element} & $\cl{\tau \in \Sig^{\HZZZ}(T) : \dives \tau \in \RM}$ & $\RM$ & $B_5(T)$ \\
		\bottomrule
	\end{tabular}
	\normalsize
\end{table}

In the $\ADG_k$ row,
$\Phi_{k+2} = \textnormal{span}\cl{v_i}_{i=0}^2$, where the $v_i$ are the
explicit $C^1$, piecewise $\P_{k+2}$ functions on $T^A$
of~\cite[(12)]{CCH_explicit}, and
$\Psi_k = \airys \Phi_{k+2} = \textnormal{span}\cl{\psi^k_i}_{i=0}^2$ is
spanned by the composite stress enrichments $\psi^k_i = \airys v_i$
of~\cite[(5)]{CCH_explicit}.
In the $\HZZZ$ row of \Cref{tab:elements}, note that the constraint
$t^T \tau n|_e \in \P_2(e)$ is imposed on each edge $e$ of $T$.  By
the convention stated after~\eqref{global_spaces}, $Q_h$ is the
Hsieh--Clough--Tocher (HCT) space \cite{HCT} for the classical
$\JM \equiv \JM_1$ Johnson--Mercier case, the Argyris space of degree
$5$ \cite{argyris_element} for $\AW$ and $\AWred$, its analogue of
degree $k+2$ for $\HZ_k$, and the Bell space \cite{bell_element} for
$\HZZZ$ and $\HZZZred$. For the arbitrary-order $\JM_k$ case, $Q_h$
consists of the $C^1$ functions that are piecewise polynomials of
degree $k+2$ on $\Th^A$. The stress spaces of $\AWred$ and
$\HZZZred$ are subspaces of those of $\AW$ and $\HZZZ$, respectively,
with smaller displacement spaces.  Here is the main result of this
section.

\begin{thm}
  \label{thm:elements}
  Each element of \Cref{tab:elements} satisfies \ref{A:exact}--\ref{A:inverse}.
\end{thm}

Its proof (given at the end of the section) proceeds mostly by
reference to existing literature, except in the case of the arbitrary-order
$\JM$ element, where new arguments are needed.  The lowest-order $\JM$
element is classical~\cite{johnson_mercier_element}, and its exact
sequence property is arguably well known: the unisolvence proof
of~\cite[Proposition~1]{johnson_mercier_element} already relies on the
Airy representation of divergence-free stresses,
citing~\cite{mercier_dissertation}, and exactness also follows from
the last item
of~\cite[Theorem~4]{christiansen_hu_finite_element_systems}. However,
its classical interpolation
estimate~\cite[Lemma~4]{johnson_mercier_element} uses an $H^2$ norm,
while~\eqref{interp_approx} requires the $H^1$ norm.  The high-order
extension $\JM_k$ uses the full space of symmetric
$H(\dive)$-conforming piecewise $\P_k$ stresses on the Alfeld split,
paired with displacements that are discontinuous piecewise $\P_{k-1}$
on the split. For $k \ge 2$, this stress space and its local exact
sequence with $C^1$ Clough--Tocher potentials already appear
in~\cite[Section~4]{ADG_element}, where they serve as a stepping stone
to the reduced Arnold--Douglas--Gupta element ($\ADG_k$ in
\Cref{tab:elements}), which has displacements that are polynomial on
each $T$. The same local sequence is also contained in the
two-dimensional Clough--Tocher complex of~\cite[Theorem~3.4,
eq.~(3.7)]{GGGN_worsey_farin} given there for all $k\ge 1$. (Its
exactness is proved in Appendix~A there for a split about any interior
point.)  A set of degrees of freedom for $\JM_k$ follows from the
recent work~\cite{chen_huang_barycentric}. However, we need a set of
degrees of freedom~\eqref{jmk_dofs} defined on $H^1$ and designed so
that the canonical interpolant commutes with the divergence.
We therefore endow $\JM_k$, for all $k \ge 1$, with the following
degrees of freedom; for $k = 1$ the spaces are those of the classical
$\JM$ element. From here on, until the proof of Theorem~\ref{thm:elements}, to
simplify notation, we drop the superscript $\JM_k$, so
$\Sigma^{\JM_k}$ becomes just $\Sigma$, etc.

\begin{defn}[The $\JM_k$ spaces]\label{defn:jmk}
  Let $k \ge 1$ be an integer. On any $T \in \Th$, set
  $W(T) = \P_{k-1}(T^A; \V),$
  $W_0(T):= W(T) \cap \RM^\perp,$
  $ Q(T) = C^1(T) \cap \P_{k+2}(T^A), $ and
  the stress space $ \Sig(T) = H(\dive, T; \S) \cap \P_k(T^A; \S)$
  endowed with the following degrees of freedom:
  \begin{subequations}\label{jmk_dofs}
    \begin{align}
      & (\tau n ,  v)_e,
      && v \in \P_k(e; \V),\ e \text{ an edge of } T,
      && 6(k+1) \text{ dofs}, \label{jmk_dofs_e}\\
      &(\dives \tau, w)_T ,
      && w \in W_0(T),
      && 3k(k+1) - 3 \text{ dofs}, \label{jmk_dofs_div}\\
      & (\tau , \airys q)_T ,
      && q \in \mathring{Q}(T),
      && \tfrac32 k(k-1) \text{ dofs}. \label{jmk_dofs_airy}
    \end{align}
  \end{subequations}
  Here
  $\mathring{Q}(T) = \cl{q \in Q(T) : q|_{\del T} = 0,\ \nabla
    q|_{\del T} = 0}$.
  For $k = 1$, \eqref{jmk_dofs_airy} is void because
  $\mathring{Q}(T) = \cl{0}$ (see \Cref{lem:jmk_local}), and the
  element is the classical $\JM$ element, with
  \eqref{jmk_dofs_div} giving three
  functionals that may replace the moments $\int_T \tau : M \, dx$, $M \in \S$,
  of~\cite[Proposition~1]{johnson_mercier_element}.
\end{defn}

None of the degrees of freedom in~\eqref{jmk_dofs} is a vertex value.
So the global $\JM_k$ spaces are given by~\eqref{global_spaces} with no
additional vertex conditions.  Each edge $e$ of $T$ is an edge of
exactly one subtriangle in $T^A$, so $\tau n|_e \in \P_k(e; \V)$ for
all $\tau \in \Sig(T)$. Besides $\mathring{Q}(T)$, we use the
zero-traction subspace
$
  \mathring{\Sig}(T) = \cl{\tau \in \Sig(T) : \tau n|_{\del T} = 0}
$ in the next result.

\begin{lemma}\label{lem:jmk_local}
  For every $k \ge 1$ and $T \in \Th$ the $\JM_k$ spaces satisfy these properties:
  \begin{enumerate}[label=\textup{(\alph*)}, ref=\textup{(\alph*)}]
  \item\label{jmk:exact} the sequence
    $\P_1(T) \hookrightarrow Q(T) \xrightarrow{\airy} \Sig(T)
    \xrightarrow{\dive} W(T) \to 0$ is an exact complex;
  \item\label{jmk:dims} $\dim Q(T) = \frac32 (k^2 + 3k + 4)$,
    $\dim \Sig(T) = \frac32 (3k+2)(k+1)$, and
    $\dim W(T) = 3k(k+1)$;
  \item\label{jmk:clamped} $\dim \mathring{Q}(T) = \frac32 k(k-1)$;
  \item\label{jmk:kernel}
    $\cl{\tau \in \mathring{\Sig}(T) : \dives \tau = 0} = \airys
    \mathring{Q}(T)$, and $\airy$ is injective on $\mathring{Q}(T)$.
  \end{enumerate}
\end{lemma}
\begin{proof}
  For $k \ge 2$, all of \ref{jmk:exact}--\ref{jmk:kernel} are
  in~\cite[Section~4]{ADG_element}. For all $k \ge 1$, \ref{jmk:exact}
  is also~\cite[Theorem~3.4, eq.~(3.7)]{GGGN_worsey_farin}, and~\ref{jmk:dims} follows
  from~\cite[Table~1]{GGGN_worsey_farin}. For $k = 1$,
  \ref{jmk:clamped} holds because the cubic HCT element is determined by
  the values and gradients at the vertices and one normal-derivative
  moment per edge~\cite{HCT}, all of which vanish on $\mathring{Q}(T)$.
  We include the short argument for~\ref{jmk:kernel}, since it covers
  all $k \ge 1$.

  For~\ref{jmk:kernel}, let $R$ be the rotation by $\pi/2$, so that
  $\airys q = R^T (\hess q)  R$ and, with $t = Rn$,
  $(\airys q) n = \del_t (R^T \nabla q)$ on each edge. If
  $q \in \mathring{Q}(T)$, then $\airys q \in \Sig(T)$
  by~\ref{jmk:exact}, and its traction vanishes because $\nabla q = 0$
  on $\del T$. Conversely, let $\tau \in \mathring{\Sig}(T)$ with
  $\dives \tau = 0$. By~\ref{jmk:exact}, $\tau = \airys q$ for some
  $q \in Q(T)$. Then $\del_t(R^T \nabla q) = 0$ on $\del T$, and
  $\nabla q$ is continuous, so $\nabla q$ equals a constant vector $c$
  on $\del T$. Let $p$ be the affine function with $\nabla p = c$ that
  agrees with $q$ at a vertex. Then $q - p \in \mathring{Q}(T)$ and
  $\airys (q - p) = \tau$. Finally, the only affine function in
  $\mathring{Q}(T)$ is zero, so $\airy$ is injective there.
\end{proof}

\begin{rem}\label{rem:chen_huang_conjecture}
  The planar case of the conjecture in
  \cite[Remark~4.6]{chen_huang_barycentric} can now be verified to be true.
  Indeed, the space
  $\Sigma^{\mathrm{div}}_{k,\phi}(T^A;\S)$ defined in their (18)
  consists of symmetric piecewise $\P_k$ tensors and is
  $H(\dive)$-conforming by their Lemma~4.5, so it is contained in
  $\Sig(T)$. Their formula (19), with $d=2$, and
  \Cref{lem:jmk_local}\ref{jmk:dims} give
  $
    \dim\Sigma^{\mathrm{div}}_{k,\phi}(T^A;\S)
    = \tfrac32(k+1)(3k+2) = \dim\Sig(T)$ for all $k \ge 1$.
  Thus the two spaces coincide, proving their conjecture for $d=2$.
\end{rem}

Let $P_W$ denote the $L^2(T)$ orthogonal projection onto $W(T)$. For
$k \ge 2$, $P_W r = r$ for all $r \in \RM$. For $k = 1$, the argument
of~\cite[eq.~(2.11)]{jay_jkm} carries over to the present
two-dimensional case to show that
$P_W: \P_1(T; \V) \to W(T)=\P_0(T^A; \V)$ is a bijection.
In either
case $P_W$ is injective on $\RM$, so $\dim P_W \RM = 3$.  Clearly, any $w \in W(T)$ satisfies $(w, r)_T=0$
for all $r \in \RM$ if and only if $(w, P_W r)_T = 0$ for all
$r \in \RM$, so
$W_0(T) = W(T) \cap \RM^\perp = W(T) \cap (P_W \RM)^\perp$, from which
the first orthogonal direct sum below follows:
\begin{equation}
  \label{eq:V-W}
  W(T) = P_W\RM \oplus W_0(T), \quad
  \dim W(T) = \dim V(T),   \quad
  V(T) := \RM \oplus W_0(T).
\end{equation}
The equality of dimensions follows because $\dim P_W \RM = \dim
\RM$. Both direct sums in~\eqref{eq:V-W} are $L^2(T)$-orthogonal,
since $W_0(T) \perp \RM$. If $k\ge 2$, then  the spaces $W(T)$ and $V(T)$
coincide as $\RM\subset W(T)$, but if $k=1$ they differ, since
$\RM \not\subset W(T)$.

\begin{lemma}\label{lem:jmk_dofs}
  The degrees of freedom~\eqref{jmk_dofs} are
  unisolvent on the $\JM_k$ stress space.
\end{lemma}
\begin{proof}
  The counts of degrees of freedom in~\eqref{jmk_dofs} add up to
  $\frac32(3k+2)(k+1) = \dim \Sig(T)$ by
  \Cref{lem:jmk_local}\ref{jmk:dims}, \ref{jmk:clamped}
  and~\eqref{eq:V-W} which shows $\dim W_0(T) = 3k(k+1) - 3$. Next,
  suppose all the data~\eqref{jmk_dofs} of $\tau \in \Sig(T)$ vanish.
  Since $\tau n|_e \in \P_k(e; \V)$, \eqref{jmk_dofs_e} gives
  $\tau \in \mathring{\Sig}(T)$. For $r \in \RM$,
  $(\dives \tau, r)_T = -(\tau, \veps(r))_T = 0$ since $\tau n = 0$ on
  $\del T$ and $\veps(r) = 0$, so $\dives \tau \in W_0(T)$.
  Then~\eqref{jmk_dofs_div} with $w = \dives \tau$ gives
  $\dives \tau = 0$. By \Cref{lem:jmk_local}\ref{jmk:kernel},
  $\tau = \airys p$ with $p \in \mathring{Q}(T)$, and~\eqref{jmk_dofs_airy}
  with $q = p$ gives $\tau = 0$.
\end{proof}

\begin{lemma}\label{lem:jmk_A}
  Let $k \ge 1$. Let $\Pi_\Sig$ be the canonical interpolant defined by
  the degrees of freedom~\eqref{jmk_dofs}, and let $\Pi_W f \in W_h$ be
  defined, for $f \in W$, by
  \begin{equation}
    \label{jmk_PiW}
    (\Pi_W f, v)_T = (f, v)_T \qquad \text{for all } v \in V(T),
  \end{equation}
  with $V(T)$ as in~\eqref{eq:V-W}.  Then $\Pi_W$ is well defined,
  coincides with $P_W$ when $k\ge 2$, and the $\JM_k$ element
  satisfies \ref{A:exact}--\ref{A:interp} with these $\Pi_\Sig$ and
  $\Pi_W$.
\end{lemma}
\begin{proof}
  The degrees of freedom~\eqref{jmk_dofs} are well defined on
  $H^1(T; \S)$, and the edge data~\eqref{jmk_dofs_e} are
  single-valued, so $\Pi_\Sig s \in \Sig_h$ for $s \in S$.  Next,
  $\Pi_W$ is well defined since the system~\eqref{jmk_PiW} defining it
  is square by~\eqref{eq:V-W}, and any $w \in W(T)$ orthogonal to
  $V(T)$ must be orthogonal to $\RM$ and therefore to itself.  The
  unique solvability of~\eqref{jmk_PiW} also implies $\Pi_W w_h = w_h$
  for $w_h \in W_h$. When $k \ge 2$, $V(T) = W(T)$ as already noted,
  so $\Pi_W = P_W$.

  To prove~\eqref{div_comm}, let $s \in S$. If $r \in \RM$, then
  $\veps(r) = 0$ and $r|_e \in \P_1(e; \V) \subs \P_k(e; \V)$, so
  integration by parts and~\eqref{jmk_dofs_e} give
  $(\dives(\Pi_\Sig s - s), r)_T = 0$. Together
  with~\eqref{jmk_dofs_div}, we obtain
  $(\dives \Pi_\Sig s, v)_T = (\dives s, v)_T$ for all $v \in V(T)$.
  Since $\dives \Pi_\Sig s|_T \in W(T)$, \eqref{jmk_PiW} gives
  $\dives \Pi_\Sig s = \Pi_W \dives s$.

  For~\eqref{interp_approx} and~\eqref{PiW_stable}, fix $T \in \Th$,
  write $\norm{\cdot}_T = \norm{\cdot}_{L^2(T)}$, and let $s \in S$.
  Let $F(\hat x) = B \hat x + b$ map a fixed reference triangle
  $\hat T$ onto $T$.  Define the double Piola map
  $\Phi_\Sig \hat\tau = (B \hat\tau B^T) \circ F^{-1}$, and
  $\Phi_W \hat w = (B \hat w) \circ F^{-1}$, let $\hat\Pi_\Sig$,
  $\hat\Pi_W$ be the operators $\Pi_\Sig$, $\Pi_W$ on $\hat T$, and
  let $\hat P_W$ denote the $L^2(\hat T)$-orthogonal projection onto
  $W(\hat T)$.  For an edge $\hat e$ of $\hat T$ or of $\hat T^A$ with
  unit normal $\hat n$, let $e = F(\hat e)$ have the unit normal
  $n = B^{-T} \hat n / \ab{B^{-T} \hat n}$. Then
  \begin{subequations}
    \label{jmk_tf}
    \begin{align}
      \dives \Phi_\Sig \hat\tau
      = \Phi_W \dive \hat\tau, & \quad
                                 \airys(\hat q \circ F^{-1}) = (\det B)^{-2} \Phi_\Sig( \airys \hat q),
                                 \label{jmk_tf_div}
      \\
      \big((\Phi_\Sig \hat\tau) n, \, v\big)_e
                               & = |\det B|\; \big(\hat\tau \hat n, \, B^T (v \circ F)\big)_{\hat e},
                                 \label{jmk_tf_edge}
      \\
      (\Phi_W \hat w, \, v)_T
                               & =
                                 |\det B|\; \big(\hat w, \,B^T (v \circ F)\big)_{\hat T},
                                 \label{jmk_tf_W}
      \\
      \big(\Phi_\Sig \hat\tau , \,\airys(\hat q \circ F^{-1})
      \big)_T
                               & =
                                 |\det B|^{-1}
                                 \big( B^T B \hat\tau B^T B , \, \airys \hat q
                                 \big)_{\hat T},
                                 \label{jmk_tf_airy}
    \end{align}
  \end{subequations}
  for all $\hat\tau \in H^1(\hat T^A; \S)$,
  $\hat w \in L^2(\hat T; \V)$, $v \in L^2(T; \V)$ or $L^2(e; \V)$,
  and $\hat q \in H^2(\hat T)$.  By~\eqref{jmk_tf_airy}, the Airy
  moments~\eqref{jmk_dofs_airy} on $T$ are in general not mapped to
  those on $\hat T$, and while we have
  \begin{equation}
    \label{eq:PW-W0}
    P_W \Phi_W = \Phi_W \hat P_W \qquad \text{ and } \qquad
    \Phi_W W_0(\hat T) = W_0(T),
  \end{equation}
  by~\eqref{jmk_tf_W},
  the test functions
  $v \in W_0(T)$ in~\eqref{jmk_dofs_div} and~\eqref{jmk_PiW} are
  mapped to $B^T (v \circ F)$, which need not lie in $W_0(\hat T)$.
  Therefore, in general, $\Pi_\Sig \Phi_\Sig \ne \Phi_\Sig \hat\Pi_\Sig$
  and $\Pi_W \Phi_W \ne \Phi_W \hat\Pi_W$, requiring us to modify the
  standard scaling argument.

  The object to which the standard scaling argument applies is
  $\tilde{s} = \Phi_\Sig \hat\Pi_\Sig \Phi_\Sig^{-1} s \in \Sig(T)$.
  By shape regularity, standard scaling arguments and the
  Bramble--Hilbert lemma give
  \begin{equation}
    \label{jmk_sigd_bd}
    \begin{aligned}
      \norm{s - \tilde{s}}_T
      &\lesssim \norm{B}^3 \norm{B^{-1}}^2 \ab{s}_{H^1(T)}
        \lesssim h_T \ab{s}_{H^1(T)},
      \\
      \norm{\dives \tilde{s}}_T
      &\lesssim \norm{B}^2 \norm{B^{-1}}^2 \ab{s}_{H^1(T)}
        \lesssim \ab{s}_{H^1(T)} ,
    \end{aligned}
  \end{equation}
  where we have used~\eqref{jmk_tf_div} for the latter. Moreover, the
  first equality of~\eqref{jmk_tf_div} with~\eqref{div_comm} on
  $\hat T$, and~\eqref{jmk_tf_edge} with~\eqref{jmk_dofs_e} on
  $\hat T$, imply
  \begin{equation}
    \label{eq:stilde-props}
    \dives \tilde s = \Phi_W \hat{\Pi}_W \Phi_W^{-1} (\dives s), \qquad
    ((\tilde s - s) n , v)_e =0,
  \end{equation}
  respectively, for all $v \in \P_k(e; \V)$.  Using these
  observations, we complete the proof of~\eqref{interp_approx} in two
  cases.

  \emph{Case $k \ge 2$.} Here $\Pi_W = P_W$ on $T$ and
  $\hat\Pi_W = \hat P_W$ on $\hat T$, so~\eqref{PiW_stable} holds with
  constant~$1$.  For~\eqref{interp_approx}, recall
  that~\eqref{div_comm} implies
  $\dives \Pi_\Sig s = \Pi_W \dives {s} = P_W \dives
  s$. Using~\eqref{eq:stilde-props},
  $\dives \tilde s = \Phi_W \hat{\Pi}_W \Phi_W^{-1} (\dives s) = P_W
  \dives s$ due to~\eqref{eq:PW-W0}, we conclude that
  $ \dives(\Pi_\Sig s - \tilde s) = 0$ and
  $\Pi_\Sig s - \tilde s \in \mathring{\Sig}(T)$ {by~\eqref{eq:stilde-props} and~\eqref{jmk_dofs_e},} so
  $\Pi_\Sig s - \tilde s = \airys q$ for some $q \in \mathring{Q}(T)$
  by \Cref{lem:jmk_local}\ref{jmk:kernel}.  Hence
  \begin{align*}
    \| \Pi_\Sigma s - s \|_T^2 =
    ( \Pi_\Sig s - s, \airys q + \tilde s - s)_T =
    ( \Pi_\Sig s - s, \tilde s - s)_T
  \end{align*}
  by~\eqref{jmk_dofs_airy}, and the Cauchy--Schwarz inequality yields
  \begin{equation}
    \label{jmk_PiSig_err}
    \norm{s - \Pi_\Sig s}_T \le \norm{s - \tilde s}_T.
  \end{equation}
  Hence~\eqref{interp_approx} follows from~\eqref{jmk_sigd_bd}.

  \emph{Case $k = 1$.}  We first prove~\eqref{PiW_stable}.  Here $P_W$
  maps an affine function to its subtriangle means and a standard
  scaling argument shows that $\| p\|_T \lesssim \| P_W p \|_T$ for
  all $p$ in $\P_1(T; \V)$.
  By~\eqref{eq:V-W}, there is an
  $r \in \RM$ and $w_0 \in W_0(T)$
  such that
  $\Pi_W f = P_W r  + w_0$.
  Choosing $v \in W_0(T)$  in~\eqref{jmk_PiW}
  shows that $w_0$ is the $L^2(T)$-orthogonal
  projection of $f$ onto $W_0(T)$, so $\| w_0 \|_T \le \| f \|_T$.
  Choosing  $v = r$  in~\eqref{jmk_PiW} gives
  $\norm{P_W r}_T^2 = (f, r)_T \lesssim \norm{f}_T
  \norm{P_W r}_T$. Since the
  decomposition of~\eqref{eq:V-W} is orthogonal,
  \begin{align*}
    \| \Pi_W f\|_T^2 &  = \|P_W r\|_T^2 + \|w_0\|_T^2 \lesssim \| f\|_T^2.
  \end{align*}

  Next, to prove~\eqref{interp_approx}, we correct the divergence of
  $\tilde{s}$, namely we find a $\sigma$ in $\mathring{\Sig}(T)$ such
  that $\dives (\tilde{s} + \sigma) = \Pi_W \dives s$. For this, since
  $\dives \tilde s$ is given by~\eqref{eq:stilde-props}, we need
  \begin{equation}
    \label{eq:sigma-correction}
        \sigma\in\mathring{\Sig}(T): \qquad
    \dives\sigma = (\Pi_W \Phi_W - \Phi_W \hat{\Pi}_W) \Phi_W^{-1} \dives s.
  \end{equation}
  Such a $\sigma$ can be found by $\sigma = \Phi_\Sig \hat \sigma$
  where $\hat \sigma$ is obtained by \Cref{lem:jmk_dofs} as the unique
  element of $ \Sig(\hat T)$ whose edge degrees of
  freedom~\eqref{jmk_dofs_e} vanish, while those
  of~\eqref{jmk_dofs_div} equal $(\hat f, w)_{\hat T}$, with
  $\hat f = \Phi_W^{-1} (\Pi_W \Phi_W - \Phi_W \hat{\Pi}_W)
  \Phi_W^{-1} \dives s$. {By~\eqref{jmk_PiW} and~\eqref{jmk_tf_W},
  $(\Pi_W g, r)_T = (g, r)_T = (\Phi_W \hat\Pi_W \Phi_W^{-1} g, r)_T$
  for all $g \in L^2(T; \V)$ and $r \in \RM$, since $B^T (r \circ F) \in \RM$; hence
  $\hat f \in W_0(\hat T)$ by~\eqref{eq:PW-W0}, and, as in the proof
  of \Cref{lem:jmk_dofs}, $\hat\sigma \in \mathring{\Sig}(\hat T)$ and
  $\dives \hat\sigma = \hat f$.} Since $\mathring{Q}(\hat T) = \{ 0\}$ when
  $k=1$, the degrees of freedom in~\eqref{jmk_dofs_airy} are empty.
  Mapping to $T$ {by $\Phi_\Sig$, which maps $\mathring{\Sig}(\hat T)$ onto
  $\mathring{\Sig}(T)$,} we find that $\sigma$
  satisfies~\eqref{eq:sigma-correction}. In addition, comparing the
  degrees of freedom of $\Pi_\Sig s$, $\tilde s$, and $\sigma$, we
  find that
  \begin{equation}
    \label{eq:Pis-tilde-sigma}
    \Pi_\Sigma s = \tilde s + \sigma.
  \end{equation}
  To bound $\norm{s - \Pi_\Sig s}_T$, we estimate~$\sigma$.  By finite
  dimensionality on the reference element,
  $\norm{\hat \sigma}_{L^2(\hat T)} \lesssim \norm{\hat f}_{L^2(\hat
    T)}$. Standard scaling arguments, \eqref{PiW_stable}
  and~\eqref{jmk_sigd_bd} then yield
  \[
    \norm{\sigma}_T
    \lesssim h_T \big(\norm{\Pi_W \dives s}_T
    + \norm{\dives {\tilde{s}}}_T\big)
    \lesssim h_T \ab{s}_{H^1(T)}.
  \]
  Thus
  $ \norm{s - \Pi_\Sig s}_T= \norm{s - \tilde{s} - \sigma }_T \le
  \norm{s - \tilde{s}}_T + \norm{\sigma}_T$. The bound above together
  with~\eqref{jmk_sigd_bd} then finishes the proof
  of~\eqref{interp_approx}.

  Finally, for~\ref{A:exact}, if $q \in Q_h$, then $\airys q \in L^2$ is
  piecewise in $\P_k$ on $\Th^A$ and divergence free, so
  $\airys q \in \Sig_h$; also $\airys q = 0$ only if
  $q \in \P_1(\Omega)$. If $\tau_h \in \Sig_h$ and
  $\dives \tau_h = 0$, exactness of~\eqref{exact-complex} gives
  $q \in H^2(\Omega)$ with $\airys q = \tau_h$. Since the second
  derivatives of $q$ are all in $\P_k$ on each triangle of $\Th^A$,
  $q$ is piecewise in $\P_{k+2}$ there, and being in $H^2$ it is
  $C^1$, so $q \in Q_h$. Finally, given $w_h \in W_h$, any standard
  regular right inverse of divergence (take, say, the one in
  \Cref{lem:continuous_decomp} later) gives $s \in S$ with
  $\dives s = w_h$, and then $\dives \Pi_\Sig s = \Pi_W w_h = w_h$.
\end{proof}

\begin{rem}\label{rem:jmk_higher}
  The proof of \Cref{lem:jmk_A} also gives higher-order rates. Let
  $1 \le m \le k+1$ and $s \in H^m(T; \S)$. Since $\hat\Pi_\Sig$
  reproduces $\P_k(\hat T; \S) \subs \Sig(\hat T)$, the
  Bramble--Hilbert lemma and scaling give
  $\norm{s - \tilde s}_T \lesssim h_T^m \ab{s}_{H^m(T)}$. For
  $k \ge 2$, \eqref{jmk_PiSig_err} then yields
  \[
    \norm{s - \Pi_\Sig s}_T \lesssim h_T^m \ab{s}_{H^m(T)},
    \qquad 1 \le m \le k+1.
  \]
  For $k = 1$ the same bound holds with $m = 2$. Indeed,
  $\dives \tilde s \in W(T)$ and $\Pi_W$ is the identity on $W(T)$,
  so~\eqref{eq:sigma-correction} reads
  $\dives \sigma = \Pi_W \dives (s - \tilde s)$. The map
  $\hat s \mapsto \dive(\hat s - \hat\Pi_\Sig \hat s)$ is bounded from
  $H^1(\hat T; \S)$ to $L^2(\hat T; \V)$ and vanishes on
  $\P_1(\hat T; \S)$, so the Bramble--Hilbert lemma, scaling,
  and~\eqref{PiW_stable} give
  $\norm{\sigma}_T \lesssim h_T \norm{\dives \sigma}_T \lesssim h_T
  \norm{\dives(s - \tilde s)}_T \lesssim h_T^2 \ab{s}_{H^2(T)}$,
  and~\eqref{eq:Pis-tilde-sigma} gives the bound.
\end{rem}

\begin{proof}[{Proof of \Cref{thm:elements}}]
  Property~\ref{A:linears} is immediate and \ref{A:inverse} is
  proved by standard scaling arguments, so in this proof, we focus on
  the remainder.  When $\Pi_W$ is the $L^2$ projection, which is the
  case for every element except $\JM_1$, properties \eqref{PiW_stable} and
  $\Pi_W w_h = w_h$ are immediate.  In each case below,
  \eqref{interp_approx} is obtained from local estimates, which are
  summed over $T \in \Th$ using bounded overlap.  We now verify
  \ref{A:exact} and \ref{A:interp} element by element.

  \strong{\textit{The $\JM_k$ case.}}  This is \Cref{lem:jmk_A}.

  \strong{\textit{The $\AW$ case.}}  Let $\Pi_\Sig$ be the operator of
  \cite[Section~4]{AW_element}; then \eqref{div_comm} is
  \cite[(3.6)]{AW_element} and \eqref{interp_approx} is
  \cite[(4.7)]{AW_element} with $m = 1$.  Exactness of~\ref{A:exact}
  is contained in the bottom row of their commutative
  diagram~\cite[p.~408]{AW_element}.

  \strong{\textit{The $\HZZZ$ case.}}  Let $\Pi_\Sig$ be the operator of
  \cite[Section~4.2]{HZZZ_element}, defined immediately before Lemma~14;
  then \eqref{div_comm} is \cite[Lemma~14, (26)]{HZZZ_element} and
  \eqref{interp_approx} is \cite[Lemma~14, (25)]{HZZZ_element} with
  $s = 1$. Exactness is \cite[Lemma~5]{HZZZ_element}.

  \strong{\textit{The $\ADG_k$ case.}} The explicit space of~\cite{CCH_explicit}
  satisfies the requirements~\cite[(4.3)--(4.4)]{ADG_element}, so we
  may let $\Pi_\Sig$ be the projection of~\cite[Section~6]{ADG_element}.
  Then \eqref{div_comm}, with $\Pi_W$ the $L^2$ projection, is
  \cite[(1.7)]{ADG_element}, and \eqref{interp_approx} is
  \cite[(6.1c)]{ADG_element} with $r = 1$. Exactness
  is~\cite[Theorem~4.3]{CCH_explicit}.

  \strong{\textit{The $\HZ_k$ case.}}  The commuting operator of
  \cite[Remark~3.1]{HZ_element} is only shown there to approximate at
  the optimal rate for $s \in H^{k+1}$, so we recall its construction
  and verify \eqref{interp_approx}.  Given $s \in S$, let $I_h s$ be
  the Scott--Zhang interpolant of $s$ into the continuous piecewise
  $\P_k(\S)$ functions, also used in~\cite[(3.7)]{HZ_element},
  satisfying
  \begin{align}
    \norm{s - I_h s}_{L^2} + h \norm{s - I_h s}_{H^1} \lesssim h \ab{s}_{H^1}.
    \label{hz_sz}
  \end{align}
  Next, let $\delta_h$ be the sum of the edge-bubble corrections of
  \cite[(3.8)]{HZ_element}, each in the stress space and supported on
  the triangle or triangles adjacent to its edge. The sum satisfies
  $\int_e \delta_h n \cdot r \, ds = \int_e (s - I_h s) n \cdot r \,
  ds$ for all $r \in \RM$.  By scaling and the trace inequality,
  $\norm{\delta_h}_{L^2(T)} + h_T \ab{\delta_h}_{H^1(T)} \lesssim
  \norm{s - I_h s}_{L^2(\omega_T)} + h_T \ab{s - I_h
    s}_{H^1(\omega_T)}$, where $\omega_T$ is the union of $T$ and its
  neighbors.  Then, for $r \in \RM$, $\veps(r) = 0$ gives
  $(\dives(s - I_h s - \delta_h), r)_T = \int_{\del T} (s - I_h s -
  \delta_h)n \cdot r \, ds = 0$.  Hence
  $g_T = \Pi_W \dives(s - I_h s - \delta_h)|_T$ is orthogonal to
  $\RM$, so by \cite[Theorem~2.2]{HZ_element} there is
  $z_T \in Z_k(T) = \cl{z \in \P_k(T;\S) : zn|_{\del T} = 0}$ with
  $\dives z_T = g_T$, chosen, say, with the  minimal $L^2(T)$ norm.  Set
  \[
    \Pi_\Sig s = I_h s + \delta_h + z,
  \]
  where $z|_T = z_T$. Since $z_T$ has zero traction and vanishes at
  the vertices of $T$, $\Pi_\Sig s \in \Sig_h$, and
  $\dives \Pi_\Sig s = \dives(I_h s + \delta_h) + \Pi_W \dives(s - I_h
  s - \delta_h) = \Pi_W \dives s$, which is \eqref{div_comm}.  The
  double Piola map preserves $Z_k(\cdot)$ and maps divergences to
  divergences (up to a factor of $B$), so comparing $z_T$
  with the image of the minimal-norm solution on a reference triangle,
  a scaling argument gives
  $\norm{z_T}_{L^2(T)} \lesssim h_T \norm{g_T}_{L^2(T)}$
  (cf.~\cite[(3.12)]{HZ_element}).  Combining these bounds with
  \eqref{hz_sz} and
  $\norm{g_T}_{L^2(T)} \le \norm{\dives(s - I_h s -
    \delta_h)}_{L^2(T)}$ gives \eqref{interp_approx}.  Finally,
  exactness~\ref{A:exact} follows
  from~\cite[Lemma~4.3]{aznaran_HZ_complex} or the diagram at the end
  of Section~6
  of~\cite{christiansen_hu_hu_nodal_finite_element_complexes}.

  \strong{\textit{The $\AWred$ case.}}  The reduced element is
  sketched in \cite[Section~7]{AW_element}, which notes that its
  stress space is not invariant under the Piola map.  We avoid this
  issue by applying a bubble correction to the $\AW$ operator.  Let
  $Z(T) = \cl{z \in \Sig^{\AW}(T) : zn|_{\del T} = 0}$. By definition,
  the AW and HZZZ zero-traction element subspaces both coincide with
  $Z(T)$.  By \cite[Lemma~4, (7)]{HZZZ_element},
  $\dives : Z(T) \to \P_1(T; \V) \cap \RM^\perp$ is bijective.  Since
  $Z(T)$ is invariant under the double Piola map and $\dives$ is
  injective on it, scaling gives
  $\norm{z}_{L^2(T)} \lesssim h_T \norm{\dives z}_{L^2(T)}$ for
  $z \in Z(T)$.  Let $\Pi_\Sig$ and $\Pi_W$ be the $\AW$ operators,
  and $P_{\RM}$ the $L^2$ projection onto the reduced displacement
  space $W_h$.  Define $\Pi_\Sig^{\rm red} s = \Pi_\Sig s - z$, where
  $z|_T \in Z(T)$ solves
  $\dives z|_T = (I - P_{\RM}) \dives \Pi_\Sig s|_T$.  Since $z$ has
  zero traction and vanishes at vertices, $\Pi_\Sig^{\rm red} s$ lies
  in the $\AW$ stress space, and
  $\dives \Pi_\Sig^{\rm red} s = P_{\RM} \Pi_W \dives s = P_{\RM}
  \dives s$ because $\RM \subs \P_1(T;\V)$. Thus
  $\Pi_\Sig^{\rm red} s$ is in the $\AWred$ stress space and satisfies
  \eqref{div_comm} with $P_{\RM}$ in place of $\Pi_W$.  Finally,
  $\norm{z}_{L^2(T)} \lesssim h_T \norm{\Pi_W \dives s}_{L^2(T)} \le
  h_T \norm{\dives s}_{L^2(T)}$, so \eqref{interp_approx} follows from
  that for $\AW$.

  For \ref{A:exact}, note that a divergence-free member of
  $\Sig^{\AW}(T)$ has divergence in $\RM$, so the divergence-free
  subspaces of the $\AW$ and $\AWred$ stress spaces coincide. By the
  above-mentioned exactness for $\AW$, both equal $\airys Q_h$.  If
  $w_h \in W_h$ for $\AWred$, then $w_h$ is also in the $\AW$
  displacement space, so exactness for $\AW$ gives $\tau_h$ in the
  $\AW$ stress space with $\dives \tau_h = w_h$. Since
  $w_h|_T \in \RM$, we have $(\dives \tau_h)|_T \in \RM$ on each $T$, so by the
  definition of the $\AWred$ element, $\tau_h$ is in the $\AWred$ stress
  space.

  \strong{\textit{The $\HZZZred$ case.}}  For \ref{A:interp}, apply
  the bubble correction constructed for $\AWred$ above to the $\HZZZ$
  operator $\Pi_\Sig$. Namely, with $Z(T)$ the same space as
  above, the same argument, with $\HZZZ$ in place of $\AW$, gives
  \eqref{div_comm} with $P_{\RM}$ in place of $\Pi_W$ and
  \eqref{interp_approx}.  Exactness is \cite[Lemma~6]{HZZZ_element}.
\end{proof}

\section{Preconditioning and Auxiliary Spaces}
\label{sec:precond}

In this section, we define and analyze an auxiliary space preconditioner, analogous to the Hiptmair--Xu (HX) preconditioner for problems in $H(\curl)$ and $H(\dive)$  \cite{HX}.
The auxiliary spaces we use are $S_h \subs S$ and $Q_h \subs Q$.
For each choice of finite element space $\Sigma_h$, we choose the corresponding $Q_h$ according to \eqref{global_spaces} and \Cref{tab:elements}.
We will take the $H^1(\Omega;\S)$-conforming auxiliary space $S_h$ to be the lowest-order symmetric-matrix-valued Lagrange space,
\[
  S_h = \cl{ s \in S : s|_T \in \P_1(T;\S) \text{ for all } T \in \Th}.
\]
Other choices, such as higher-order Lagrange spaces, are also possible, but in the remainder of this work we will consider only the lowest-order case.
In order to account for the $\beta$-weighted bilinear form \eqref{eq:a-beta}, we define the weighted $H^1$ norm on the space $S$,
\begin{equation}
  \label{eq:weighted-h1-norm}
  \| s \|_{H^1,\beta}^2 = \beta \| s \|_{L^2}^2 + \| \nabla s \|_{L^2}^2,
\end{equation}
as well as the $\beta$-weighted $H^2$ norm on $Q$,
\begin{equation}
  \label{eq:weighted-h2-norm}
  \| q \|_{H^2,\beta}^2 = \beta \| q \|_{H^2}^2.
\end{equation}
Additionally, we will require the use of a symmetric positive-definite smoother $R$ on $\Sigma_h$.
Standard smoothers such as Jacobi, symmetric Gauss--Seidel, or vertex patch Schwarz smoothers are valid choices.

To define the auxiliary space preconditioner, we require transfer operators $R_S : S_h \to \Sigma_h$ and $R_Q : Q_h \to \Sigma_h$.
We set $R_S = \Pi_\Sigma$ from \ref{A:interp} and $R_Q = \airy$.
Let $A_S$ denote the matrix that induces the weighted $H^1$ norm \eqref{eq:weighted-h1-norm} on $S_h$, and let $A_Q$ denote the matrix that induces the weighted $H^2$ norm \eqref{eq:weighted-h2-norm} on $Q_h$.
Then, the ideal auxiliary space preconditioner $B$ is given by
\begin{equation}
  \label{eq:aux-precond}
  B = R + R_S A_S^{-1} R_S^T + R_Q A_Q^{-1} R_Q^T.
\end{equation}
In practice, we may replace $A_S^{-1}$ and $A_Q^{-1}$ with spectrally equivalent preconditioners $B_S$ and $B_Q$.
The main tool we will use to analyze the preconditioner is the auxiliary space lemma, which we state in a form very similar to that of \cite[Theorem 6.1]{Xu2009}.

\begin{thm}[Auxiliary Space Lemma]
  \label{thm:aux-space}
  Let $A : \Sigma_h \to \Sigma_h'$ be the operator induced by the bilinear form \eqref{eq:a-beta}.
  Suppose that the following conditions hold:
  \begin{align}
    \label{eq:aux-S}
    \| R_S s \|_{H(\dive),\beta} &\leq c_S \| s \|_{H^1,\beta} \quad\text{for all $s \in S_h$}, \\
    \label{eq:aux-Q}
    \| R_Q q \|_{H(\dive),\beta} &\leq c_Q \| q \|_{H^2,\beta} \quad\text{for all $q \in Q_h$}, \\
    \label{eq:aux-R}
    \| \sigma \|_{H(\dive),\beta} &\leq c_R \| \sigma \|_{R^{-1}} \quad\text{for all $\sigma \in \Sigma_h$},
  \end{align}
  and, for all $\sigma_h \in \Sigma_h$, there exist $\tilde{\sigma}_h \in \Sigma_h$, $s_h \in S_h$, and $q_h \in Q_h$ such that $\sigma_h = \tilde{\sigma}_h + R_S s_h + R_Q q_h$, and
  \begin{equation}
    \label{eq:aux-decomp}
    \| \tilde{\sigma}_h \|_{R^{-1}} + \| s_h \|_{H^1,\beta} + \| q_h \|_{H^2,\beta} \leq c_0 \| \sigma_h \|_{H(\dive),\beta}.
  \end{equation}
  Then, the preconditioner $B$ defined by \eqref{eq:aux-precond} satisfies
  \[
      \kappa(BA) \leq c_0^2(c_R^2 + c_S^2 + c_Q^2).
  \]
\end{thm}

The remainder of this section is devoted to demonstrating the conditions \eqref{eq:aux-S}, \eqref{eq:aux-Q}, \eqref{eq:aux-R}, and \eqref{eq:aux-decomp}.

\begin{lemma}
  \label{lem:transfer-bounds}
  Conditions \eqref{eq:aux-S} and \eqref{eq:aux-Q} hold, i.e.
  \begin{align*}
    \| \Pi_\Sigma s \|_{H(\dive),\beta} &\lesssim \| s \|_{H^1,\beta}, \\
    \norm{ \airy q }_{H(\dive),\beta} &\lesssim \| q \|_{H^2,\beta}.
  \end{align*}
\end{lemma}
\begin{proof}
  By \eqref{div_comm}--\eqref{PiW_stable} and the inverse inequality,
  \begin{align*}
    \| \Pi_\Sigma s \|_{H(\dive),\beta}^2
      &= \beta \| \Pi_\Sigma s \|_{L^2}^2 + \norm{ \dive \Pi_\Sigma s }_{L^2}^2 \\
      &= \beta \| \Pi_\Sigma s \|_{L^2}^2 + \| \Pi_W \dive s \|_{L^2}^2 \\
      &\lesssim \beta ( \| s \|_{L^2}^2 + h^2 \| s \|_{H^1}^2 ) + \norm{ \dive s }_{L^2}^2 \\
      &\lesssim \| s \|_{H^1,\beta}^2,
  \end{align*}
  proving the first condition.
    Since $\dive \airy q = 0$ and $\norm{ \airy q }_{L^2}^2 \lesssim \| q \|_{H^2}^2$, the second condition also holds.
\end{proof}

Condition \eqref{eq:aux-R} concerns the smoother $R$.
This condition is satisfied by most standard choices of smoothers such as Jacobi and symmetric Gauss--Seidel.
We briefly show that this condition holds for any Schwarz smoother with the finite overlap property.

\begin{lemma}
  \label{lem:smoother-finite-overlap}
  Suppose that the space $\Sigma_h$ is decomposed as $\Sigma_h = \sum_{j=1}^J \Sigma_j$ satisfying the finite overlap property, i.e.\ for any $\sigma_h = \sum_{j=1}^J \sigma_j$,
  \[
    \| \sigma_h \|_{H(\dive),\beta}^2 \lesssim \sum_{j=1}^J \| \sigma_j \|_{H(\dive),\beta}^2.
  \]
  Let $I_j : \Sigma_j \hookrightarrow \Sigma_h$ denote the inclusion map, and let $A_j$ denote the operator induced by the bilinear form $a_\beta(\cdot\,,\cdot)$ on the space $\Sigma_j$.
  Then, the additive Schwarz smoother
  \[
    R = \sum_{j=1}^J I_j A_j^{-1} I_j^T
  \]
  satisfies condition \eqref{eq:aux-R}, i.e.
  \[
    \| \sigma_h \|_{H(\dive),\beta} \lesssim \| \sigma_h \|_{R^{-1}}.
  \]
\end{lemma}
\begin{proof}
  By the identity \cite[Lemma 2.4]{Xu2002},
  \begin{align*}
    \| \sigma_h \|_{R^{-1}}^2
      = a_\beta( (RA)^{-1} \sigma_h, \sigma_h)
      &= \inf_{\sum_j \sigma_j = \sigma_h} \sum_{j=1}^J \| \sigma_j \|_{H(\dive),\beta}^2
      \gtrsim \| \sigma_h \|_{H(\dive),\beta}^2,
  \end{align*}
  by the finite overlap property.
\end{proof}

We will also assume that the smoother satisfies the estimate
\begin{equation}
  \label{eq:smoother-h-bound}
  \| \sigma \|_{R^{-1}}^2 \lesssim (\beta + h^{-2}) \| \sigma \|_{L^2}^2.
\end{equation}
This too is satisfied by standard smoothers.
Any Schwarz smoother corresponding to an $L^2$-stable space decomposition also satisfies this estimate.
\begin{lemma}
  \label{lem:smoother-l2-stable}
  Suppose that the space decomposition and smoother are as in \Cref{lem:smoother-finite-overlap}, and the space decomposition is $L^2$ stable in the sense that for any $\sigma_h \in \Sigma_h$ there exist $\sigma_j \in \Sigma_j$ such that $\sigma_h = \sum_{j=1}^J \sigma_j$ and
  \begin{equation}
    \label{eq:l2-stable-decomp}
    \sum_{j=1}^J \| \sigma_j \|_{L^2}^2 \lesssim \| \sigma_h \|_{L^2}^2.
  \end{equation}
  Then, the additive Schwarz smoother $R$ satisfies \eqref{eq:smoother-h-bound}.
\end{lemma}
\begin{proof}
  By the same identity as in the proof of \Cref{lem:smoother-finite-overlap},
  \begin{align*}
    \| \sigma_h \|_{R^{-1}}^2
      &= \inf_{\sum_j \sigma_j = \sigma_h} \sum_{j=1}^J \| \sigma_j \|_{H(\dive),\beta}^2
      = \inf_{\sum_j \sigma_j = \sigma_h} \sum_{j=1}^J \left( \beta \| \sigma_j \|_{L^2}^2 +  \| \dive \sigma_j \|_{L^2}^2  \right) \\
      &\lesssim \inf_{\sum_j \sigma_j = \sigma_h} \sum_{j=1}^J \left( \beta \| \sigma_j \|_{L^2}^2 +  h^{-2} \| \sigma_j \|_{L^2}^2  \right) \\
      &\lesssim (\beta + h^{-2}) \| \sigma_h \|_{L^2}^2,
  \end{align*}
  by the inverse inequality and $L^2$ stability of the decomposition.
\end{proof}

Define
\begin{align}
	\sskew \begin{bmatrix} m_{11} & m_{12} \\ m_{21} & m_{22} \end{bmatrix}
		&= m_{12} - m_{21}
		& \rot u &= \begin{bmatrix}\del_2 u \\ -\del_1 u \end{bmatrix}
		& \vecrot \begin{bmatrix} u_1 \\ u_2 \end{bmatrix}
		&= \begin{bmatrix} \del_2 u_1 & - \del_1 u_1 \\
		\del_2 u_2 & - \del_1 u_2 \end{bmatrix}
\end{align}
We also use $\vecdiv$ to mean $\dive$ with a matrix argument where
there might be confusion.
Note
\begin{align}
	\sskew \vecrot &= -\dive \label{bgg_commute}\\
	\airy &= \vecrot \rot \label{rotrot_airy} \\
	\dive \rot &= 0 \label{div_rot_zero}
\end{align}

We now turn to the stable decomposition condition~\eqref{eq:aux-decomp}.
    Our approach follows that of~\cite{GopalNeumuVassi18},
where regularized Poincar\'e operators were used to derive
a regular decomposition and, subsequently, a stable discrete
decomposition for the de Rham complex.
We construct a right inverse of $\vecdiv$ on symmetric matrices using the
regular potentials of Costabel and McIntosh~\cite[Theorem~4.9(b)]{de_rham_integrals}.
Although their theorem states a potential at each Sobolev order, its proof
shows how to choose the same potential operator at all orders.
Temporarily using their objects $H^t(\Omega, \Lambda^\ell), R_\ell$ and $K_\ell$,
define  $Z_\ell^t = \{ u \in H^t(\Omega;\Lambda^\ell): du = 0\}$ for
$1\le \ell \le n$ on a bounded contractible  Lipschitz domain $\Omega \subset \bb R^n$.
By exactness, $d:H^1(\Omega;\Lambda^{\ell-1})\to Z_\ell^0$ is onto.
Fix any bounded linear right inverse $G_\ell: Z_\ell^0 \to H^1(\Omega;\Lambda^{\ell-1}) $ of this map, say the one  obtained
by choosing the primitive of minimum $H^1$ norm.
By~\cite[Theorem~4.6 and Eq.~(4.8)]{de_rham_integrals}, $dR_\ell+R_{\ell+1}d=I-K_\ell$,
where $R_\ell$ gains one Sobolev order and $dK_{\ell-1}=K_\ell d$.
The operators $K_\ell$ are smoothing, i.e.,
$\|K_\ell w\|_{H^{t_1}(\Omega)}\le C_{t_1,t_2}\|w\|_{H^{t_2}(\Omega)}$
for any $t_1,t_2\in\R$.
In particular, for any $u\in Z_\ell^t$, we have $K_\ell u\in Z_\ell^0$. Hence, letting
$\tilde G u = R_\ell u+G_\ell K_\ell u$, we find that
$\tilde G:  Z_\ell^t \to H^{\min(1, t+1)}(\Omega, \Lambda^{\ell-1})$ is a bounded linear operator with the property $d \tilde G u = u$ for all $u \in Z_\ell^t$. Set
$\tilde R_\ell u=R_\ell u+K_{\ell-1}\tilde G u$.
The smoothing property of $K_{\ell-1}$ now implies that
the same operator
\begin{equation}
  \label{eq:corrected-CM-Rtilde}
  \tilde R_\ell:Z_\ell^t\to H^{t+1}(\Omega;\Lambda^{\ell-1})
  \quad\text{is bounded for every } t\in\R,
\end{equation}
and the right inverse property
  $d\tilde R_\ell u=u-K_\ell u+K_\ell d \tilde G u=u$ holds for any $u \in Z_\ell^t$.

We return to our simply connected polygonal domain in $\R^2$, which is contractible.
Under the identifications $v=(v_1,v_2)\leftrightarrow v_1\,dx_2-v_2\,dx_1$
and $f\leftrightarrow f\,dx_1\wedge dx_2$, the two exterior derivatives
are $\rot$ and $\dive$.
Set $R_{\dive}=\tilde R_2 $ and $R_{\rot}=\tilde R_1(I-R_{\dive}\dive) $.
The argument of $\tilde R_1$ is divergence free since $\dive \tilde R_2=I$.
By~\eqref{eq:corrected-CM-Rtilde} at order $t-1$,
$R_{\dive}\dive$ is bounded on $H^t(\Omega;\V)$.
Applying~\eqref{eq:corrected-CM-Rtilde} also  at order $t$ now shows that
both $R_{\dive}$ and $R_{\rot}$ gain one Sobolev order, i.e.,
$R_{\dive}: H^t(\Omega) \to H^{t+1}(\Omega; \V)$ and
$R_{\rot} : H^t(\Omega; \V) \to H^{t+1}(\Omega)$ are bounded linear operators.
Using $d\tilde R_\ell u=u$ for  $u \in Z_\ell^t$, we obtain
\begin{equation}
  \label{eq:planar_potentials}
  \dive R_{\dive}=I,\qquad \rot R_{\rot}+R_{\dive}\dive=I.
\end{equation}
We write $R_{\vecdiv}$ for $R_{\dive}$ applied to each component
of a vector to form the rows of a matrix, and $R_{\vecrot}$ for
$R_{\rot}$ applied to each row of a matrix.

\begin{lemma} \label{lem:stress_homotopy}
	There exist linear operators $T_{\vecdiv}$ and $T_{\airy}$
	which, for every $t\in\R$, define continuous mappings
	\begin{align}
		T_{\vecdiv}&: H^t(\Omega) \otimes \V \to H^{t+1}(\Omega) \otimes \S \\
		T_{\airy}&: H^t(\Omega) \otimes \S \to H^{t+2}(\Omega)
	\end{align}
	and
	\begin{align}
		I &= T_{\vecdiv} \vecdiv + \airy T_{\airy} \label{stress_homotopy}
	\end{align}
\end{lemma}
\begin{proof}
	Define
	\begin{align}
		T_{\vecdiv} &= R_{\vecdiv} +\ul{\rot} R_{\dive} \sskew R_{\vecdiv} \label{T_div_def}\\
		T_{\airy} &= R_{\rot} R_{\vecrot} (I - T_{\vecdiv} \vecdiv) \label{T_airy_def}
	\end{align}
	To show that the outputs of $T_{\vecdiv}$ are symmetric,
	we apply \eqref{bgg_commute}:
	\begin{align}
		\sskew T_{\vecdiv} &= \sskew R_{\vecdiv} + \sskew \vecrot R_{\dive} \sskew R_{\vecdiv} \\
		&= \sskew R_{\vecdiv} - \dive R_{\dive} \sskew R_{\vecdiv} \\
		&= \sskew R_{\vecdiv} - \sskew R_{\vecdiv} 
                  = 0.
	\end{align}
	Both terms in~\eqref{T_div_def} map $H^t$ continuously into $H^{t+1}$,
	since the second term contains two liftings and one derivative.
	Hence $I-T_{\vecdiv}\vecdiv$ is bounded on $H^t$, and the two liftings
	in~\eqref{T_airy_def} give the asserted $H^{t+2}$ bound.

	To show \eqref{stress_homotopy},
	we first apply \eqref{T_airy_def} and \eqref{rotrot_airy}:
	\begin{align}
		\airy T_{\airy} = \vecrot \rot R_{\rot} R_{\vecrot} (I - T_{\vecdiv} \vecdiv) \label{airy_t_airy}
	\end{align}
	We claim that $\vecrot \rot R_{\rot} R_{\vecrot}$ is identity on
	$\tau = (I - T_{\vecdiv} \vecdiv) \omega$ for any symmetric $\omega$;
	this will establish \eqref{stress_homotopy} by cancelling
	$\vecrot \rot R_{\rot} R_{\vecrot}$ in \eqref{airy_t_airy}.
	To prove the claim,
	we combine \eqref{T_div_def}, \eqref{div_rot_zero},
	and
	\eqref{eq:planar_potentials} to yield
	\begin{align}
		\vecdiv T_{\vecdiv} = \vecdiv R_{\vecdiv} + \vecdiv \vecrot R_{\dive} \sskew R_{\vecdiv} = I + 0 = I \label{Tdiv_right_inverse}
	\end{align}
	From this,
	\begin{align}
	\vecdiv \tau = \vecdiv (I - T_{\vecdiv} \vecdiv) \omega
		= (\vecdiv - \vecdiv) \omega = 0
	\end{align}
	As such, we apply
	\eqref{eq:planar_potentials} to see $\vecrot R_{\vecrot} \tau = \tau$,
	and combine this with \eqref{bgg_commute} to establish
	\begin{align}
		\dive R_{\vecrot} \tau = - \sskew \vecrot R_{\vecrot} \tau = -\sskew \tau = 0
	\end{align}
	Applying 
	\eqref{eq:planar_potentials} to $R_{\vecrot}\tau$ yields
	$\rot R_{\rot} R_{\vecrot} \tau = R_{\vecrot} \tau$, so
	\begin{align}
		\vecrot \rot R_{\rot} R_{\vecrot} \tau = \vecrot R_{\vecrot} \tau = \tau,
	\end{align}
	confirming the claim, hence proving \eqref{stress_homotopy}.
\end{proof}

\begin{lemma}\label{lem:continuous_decomp}
	For any $\sig \in \Sig$, there are $s \in S, q \in Q$ such that
	\begin{align}
          \label{sig_continuous_decomp}
          \sig &= s + \airys q,
  \end{align}
  and
  \begin{align}
          \norm{s}_{H^1} &\lesssim \norm{\dives \sig}_{L^2}, \\
          \norm{s}_{L^2} &\lesssim \norm{\sig}_{L^2}.
	\end{align}
\end{lemma}
\begin{proof}
	Let $s = T_{\vecdiv} \vecdiv \sigma$ and $q = T_{\airy} \sigma$,
	so that \eqref{sig_continuous_decomp} follows from \eqref{stress_homotopy}.
	From the continuity of $T_{\vecdiv}$, we conclude
	$\norm{s}_{H^1} \lesssim \norm{\dive \sig}_{L^2}$.
	The continuity of $T_{\airy}$ yields
	$\norm{\sig}_{L^2} \gtrsim \norm{q}_{H^2} 
	{}\gtrsim{} \norm{\airy q}_{L^2} $.
	As such,
	\begin{align}
		\norm{s}_{L^2} = \norm{\sig - \airy q}_{L^2} \leq \norm{\sig}_{L^2} + \norm{\airy q}_{L^2}
		\lesssim \norm{\sig}_{L^2},
	\end{align}
	completing the proof.
\end{proof}

\begin{lemma}\label{lem:discrete_complex_stability}
	For any $\sig_h \in \Sig_h$ with $\dives \sig_h = 0$, there is $q_h \in Q_h$
	with $\airys q_h = \sig_h$ and $\norm{q_h}_{H^2} \lesssim \norm{\sig_h}_{L^2}$.
\end{lemma}
\begin{proof}
	Apply \ref{A:exact} to find $\tilde{q}_h$ with $\airys \tilde{q}_h = \sig_h$.
	Apply \cite[Theorem 3.1.1]{ciarlet_fem_for_elliptic} to $\tilde{q}_h$ to find a polynomial $p$ of degree at most 1 with $\norm{\tilde{q}_h + p}_{H^2} \lesssim \ab{\tilde{q}_h}_{H^2} \lesssim \norm{\sigma_h}_{L^2}$.
  Defining $q_h = \tilde{q}_h + p$ yields $\airys q_h = \sig_h$ and the result.
\end{proof}

The analysis will also require the use of an $H^1$-stable interpolation operator $\Pi_S : S \to S_h$.

\begin{lemma}\label{lem:scott_zhang_interp}
	There exists a linear operator $\Pi_S: S \to S_h$ such that
	\begin{align}
		\norm*{\Pi_S s}_{H^1} &\lesssim \norm{s}_{H^1}, \label{scott_zhang_stable}\\
		\norm*{(I - \Pi_S) s}_{L^2} &\lesssim h \norm{s}_{H^1}. \label{scott_zhang_approx}
	\end{align}
\end{lemma}
\begin{proof}
	We let $\Pi_S$ be the componentwise Scott--Zhang interpolant of \cite[(2.13)]{scott_zhang_interpolation}.
	Applying \cite[Corollary 4.1]{scott_zhang_interpolation} to components of $s \in S$
	and summing across them yields \eqref{scott_zhang_stable}.
	Applying \cite[Theorem 4.1]{scott_zhang_interpolation}
	the same way yields \eqref{scott_zhang_approx}.
\end{proof}

\begin{lemma}\label{lem:three_part_decomp}
	For any $\sig_h \in \Sh$ there are $\tilde{\sig}_h \in \Sig_h, s_h \in S_h, q_h \in Q_h$ such that
	\begin{align}
		\sig_h &= \tilde{\sig}_h + \Pi_\Sig s_h + \airys q_h \label{three_part_decomp}
	\end{align}
	and, for any $\beta > 0$,
  \[
    \norm{\tilde{\sig}_h}_{L^2} \lesssim h \norm{\dives \sig_h}_{L^2}, \qquad
	  \norm{s_h}_{H^1,\beta} \lesssim \norm{\sig_h}_{H(\dive),\beta}, \qquad
	  \norm{q_h}_{H^2} \lesssim \norm{\sig_h}_{L^2}.
  \]
\end{lemma}

\begin{proof}
	First apply \Cref{lem:continuous_decomp} to find $s \in S, q \in Q$ such that $\sig_h = s + \airys q$ satisfying
	\begin{align}
		\norm{s}_{H^1} &\lesssim \norm{\dives \sig_h}_{L^2}, \\
		\norm{s}_{L^2} &\lesssim \norm{\sig_h}_{L^2}.
	\end{align}

	Consider the decomposition
	\begin{align}
		\sig_h = \Pi_\Sig (s - \Pi_S s)
		+ \Pi_\Sig \Pi_S s
		+ (\sig_h - \Pi_\Sig s) \label{decomp_with_interpolants}.
	\end{align}
  To obtain the decomposition \eqref{three_part_decomp}, we set $\tilde{\sig}_h = \Pi_\Sig(s - \Pi_S s)$, $s_h = \Pi_S s$, and find $q_h$ such that $\airy q_h = \sig_h - \Pi_\Sig s$.
  First, we establish that such a $q_h$ exists.
  Observe that
	\begin{align}
		\dives (\sig_h - \Pi_\Sig s)
		&= \dives \sig_h - \Pi_W \dives s \\
		&= \dives \sig_h - \Pi_W \dive (\sig_h - \airys q)\\
		&= \dives \sig_h - \Pi_W \dives \sig_h\\
		&= 0.
	\end{align}
	Therefore, we may apply \Cref{lem:discrete_complex_stability} to find $q_h \in Q_h$ with $\airys q_h = \sig_h - \Pi_\Sig s$, and
	\begin{align}
		\norm{q_h}_{H^2} &\lesssim \norm{\sig_h - \Pi_\Sig s}_{L^2} \\
		&\leq \norm{\sig_h}_{L^2} + \norm{\Pi_\Sig s}_{L^2} \\
		&\lesssim \norm{\sig_h}_{L^2} + \norm{s}_{L^2} + h \norm{s}_{H^1} \\
		&\lesssim \norm{\sig_h}_{L^2} + \norm{\sig_h}_{L^2} + h \norm{\dive \sig_h}_{L^2} \\
    &\lesssim \norm{\sig_h}_{L^2},
	\end{align}
  using \eqref{interp_approx} and \ref{A:inverse}, proving the desired bound on $\norm{q_h}_{H^2}$.

	It remains to bound the terms $s_h = \Pi_S s$ and $\tilde{\sig}_h = \Pi_\Sig(s - \Pi_S s)$.
	Applying \eqref{scott_zhang_stable} of \Cref{lem:scott_zhang_interp} yields
	\begin{align}
		\norm{\Pi_S s}_{H^1} \lesssim \norm{s}_{H^1} \lesssim \norm{\dives \sig_h}_{L^2},
	\end{align}
  and applying also \eqref{scott_zhang_approx} gives
  \begin{align}
		\norm{\Pi_S s}_{L^2}
      \lesssim \norm{s}_{L^2} + h \norm{s}_{H^1}
      \lesssim \norm{s}_{L^2} + h \norm{\dive \sigma_h}_{L^2}
      \lesssim \norm{\sig_h}_{L^2},
	\end{align}
  by \ref{A:inverse}, which together give $\norm{s_h}_{H^1,\beta} \lesssim \norm{\sig_h}_{H(\dive),\beta}$, as desired.
	Using \Cref{lem:scott_zhang_interp} again, we obtain
	\begin{align}
		\norm{\Pi_\Sig (s - \Pi_S s)}_{L^2}
		&\leq \norm{(I - \Pi_\Sig) (I - \Pi_S) s}_{L^2} + \norm{(I - \Pi_S) s}_{L^2} \\
		&\lesssim h\norm{(I - \Pi_S) s}_{H^1} + h\norm{s}_{H^1} \\
		&\lesssim h(\norm{s}_{H^1} + \norm{\Pi_S s}_{H^1}) + h\norm{s}_{H^1} \\
		&\lesssim h \norm{\dives \sig_h}_{L^2},
	\end{align}
  which gives the desired estimate on $\| \tilde{\sig}_h \|_{L^2}$.
\end{proof}

\begin{thm}
  \label{thm:precond}
  Assume that the smoother $R$ satisfies conditions \eqref{eq:aux-R} and \eqref{eq:smoother-h-bound}.
  Then, the hypotheses of \Cref{thm:aux-space} hold, and the auxiliary space preconditioner \eqref{eq:aux-precond} satisfies
  \[
    \kappa(BA) \lesssim 1.
  \]
\end{thm}
\begin{proof}
  Conditions \eqref{eq:aux-S} and \eqref{eq:aux-Q} were shown in \Cref{lem:transfer-bounds}.
  To demonstrate the stable decomposition, choose $\tilde{\sigma}_h$, $s_h$, and $q_h$ as in \Cref{lem:three_part_decomp}.
  It is immediate that $\| s_h \|_{H^1,\beta} \lesssim \| \sigma_h \|_{H(\dive),\beta}$ and $\| q_h \|_{H^2,\beta} \lesssim \| \sigma_h \|_{H(\dive),\beta}$.
  It remains to show that $\| \tilde{\sigma}_h \|_{R^{-1}} \lesssim \| \sigma_h \|_{H(\dive),\beta}$.
  By \eqref{eq:smoother-h-bound}, and since $\| \tilde{\sigma}_h \|_{L^2} \lesssim h \| \dive\sigma_h \|_{L^2}$,
  \begin{align*}
    \| \tilde{\sigma}_h \|_{R^{-1}}^2
      &\lesssim (\beta + h^{-2}) \| \tilde{\sigma}_h \|_{L^2}^2 \\
      &\lesssim (\beta + h^{-2}) h^2 \| \dive \sigma_h \|_{L^2}^2 \\
      &\lesssim \beta \| \sigma_h \|_{L^2}^2 + \| \dive \sigma_h \|_{L^2}^2 = \| \sigma_h \|_{H(\dive),\beta}^2
  \end{align*}
  by the inverse inequality.
  The conclusion follows.
\end{proof}

\section{Numerical Results}
\label{sec:results}

We now numerically study the performance of the auxiliary preconditioner $B$ given by \eqref{eq:aux-precond}.
We have implemented the discretization and preconditioner in the MFEM finite element library \cite{Anderson2020,Andrej2024}.
In this section, we report results for the lowest-order Johnson--Mercier ($k=1$), Arnold--Winther, and Hu--Zhang ($k=3$) elements.
Throughout this section, we use a vertex patch smoother, i.e.\ the spaces $\Sigma_j$ are associated with all elements incident to the $j$th vertex in the mesh.
We damp the smoother by a factor of $1/3$, which corresponds to the finite overlap constant for such patches.
By \Cref{lem:smoother-finite-overlap,lem:smoother-l2-stable}, it is straightforward to see that the conditions of \Cref{thm:precond} are satisfied.

In the experiments below, we report both condition numbers and iteration counts.
Condition numbers are estimated using the Lanczos algorithm with up to 700 iterations.
We report preconditioned conjugate gradient iterations using a relative tolerance of $10^{-8}$.
Unless stated otherwise, the right-hand side is randomly sampled from a centered Gaussian distribution with covariance induced by the bilinear form $a_\beta(\cdot\,,\cdot)$, and natural boundary conditions are enforced at domain boundaries.

\subsection{Unit square}
\label{sec:unit-square}

In this test case, we take $\Omega = [0,1]^2$ and $\beta = 1$, and use an $n_x \times n_x$ Cartesian grid, with each cell split on the diagonal.
We first confirm $h$-robustness of the preconditioner by varying $n_x$.
We consider both the use of exact inverses and multigrid preconditioners for the auxiliary space solvers $B_S$ and $B_Q$.
In the case of exact inverses, we take $B_S = A_S^{-1}$ and $B_Q = A_Q^{-1}$ in order to isolate the effect of the auxiliary space preconditioner.
In practice, the use of exact inverses is infeasible, and so we also consider the use of multigrid preconditioners on the auxiliary spaces, in which case $B_S$ and $B_Q$ each represent a single V-cycle using three Gauss--Seidel pre- and post-smoothing steps.
Note that the coarse spaces of the $H^2$ space $Q$ are not nested, i.e.\ $Q_H \not\subseteq Q_h$.
In this case, the intergrid prolongation operators are given by appropriately averaged nodal interpolants \cite{Bramble1995}.

The results are shown in \Cref{tab:unit-square}.
These results demonstrate that the condition number and iteration counts for the preconditioned system remain bounded under $h$-refinement.
We also display the ratios of the dimensions of the auxiliary spaces $S_h$ and $Q_h$ to the dimension of the space $\Sigma_h$ to give an indication of the relative cost of the preconditioner $B$ compared with application of the operator $A$.

\begin{table}
  \caption{Condition number, CG iterations, and space dimensions for the unit square test case under $h$-refinement.}
  \label{tab:unit-square}
  \input{tables/multigrid_table.tex}
\end{table}

We also study the robustness of the preconditioner with respect to $\beta$.
This case is of importance for time-dependent problems, where $\beta \sim \Delta t^{-1}$.
Multigrid V-cycles are used for the auxiliary space solvers.
The results are shown in \Cref{tab:coeff}.
We observe that the preconditioner remains robust with respect to $\beta$ for all of the element types and mesh sizes.

\begin{table}
  \caption{Condition number and CG iteration counts on the unit square, varying $\beta$.}
  \label{tab:coeff}

  \input{tables/coeff_table.tex}
\end{table}

\subsection{Unstructured meshes}
\label{sec:unstructured}

\begin{figure}
  \includegraphics[width=\linewidth]{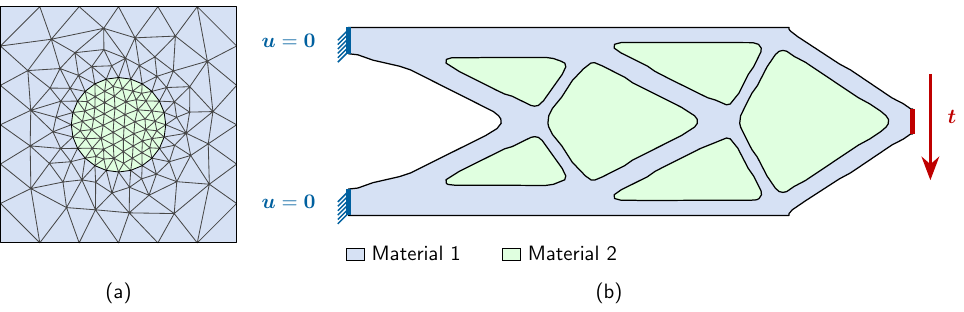}
  \caption{
    Left panel: coarse mesh of the domain in \Cref{sec:unstructured}, consisting of 276 triangles, partitioned between two material types.
    Right panel: cantilever geometry used in the linear elasticity problem in \Cref{sec:cantilever}.
  }
  \label{fig:meshes}
\end{figure}

We now consider the application of the preconditioner to unstructured meshes and problems with coefficient contrast.
In this example, the domain is $\Omega = [0,1]^2 = \Omega_1 \cup \Omega_2$, where $\Omega_2$ is a disc of radius 0.2 centered at $(0.5, 0.5)$.
The domain is meshed with an unstructured mesh of triangles, aligned to the interface that separates the two materials.
The coarse mesh is shown in \Cref{fig:meshes}.
This mesh is refined uniformly three times to obtain a fine mesh with 17,664 elements.
In the material 1 region, we use weight $\beta_1 = 1$, and in the material 2 region, we vary $\beta_2 \in \{ 10^{-6}, 10^{-3}, 1, 10^3, 10^6 \}$ to study the effect of heterogeneous coefficients.

In \Cref{tab:disc}, we show the preconditioned conjugate gradient iterations required to converge to a relative residual of $10^{-8}$.
As in the previous example, we use a geometric multigrid V-cycle for each of the auxiliary space solvers, and a damped vertex patch smoother.
Across 12 orders of magnitude, we observe only a moderate increase in the number of iterations in the case of large $\beta_2$.
We note that the case of coefficient contrast is not addressed by the theory developed in this paper.

\begin{table}
  \caption{Condition number and CG iteration count for the disc test case.}
  \label{tab:disc}
  \input{tables/disc_table.tex}
\end{table}

\subsection{Linear elasticity}
\label{sec:cantilever}

As a final example, we consider a linear elasticity problem in the mixed Hellinger--Reissner formulation.
The governing equations are
\begin{align*}
  (\mathcal{A} \sigma_h, \tau_h) + (u_h, \dive \tau_h) &= 0, \\
  (\dive \sigma_h, v_h) &= (f, v_h),
\end{align*}
for all $\tau_h \in \Sigma_h$ and all $v_h \in W_h$.
In the above, $\mathcal{A} : \S \to \S$ is the compliance tensor, given by
\[
  \mathcal A\sigma = \frac{1}{2\mu} \left( \sigma-\frac{\lambda}{2\mu+d\lambda} \operatorname{tr}(\sigma)I \right),
\]
where $\lambda$ and $\mu$ are the Lamé parameters, and $d=2$ is the spatial dimension.
Of particular interest is the nearly incompressible limit, as $\lambda \to \infty$.
All of the spaces considered in this paper are uniformly inf-sup stable with respect to the Lamé parameter $\lambda$, and therefore do not suffer from volumetric locking \cite{AW_element}.
We are interested in preconditioners that do not degrade in the nearly incompressible regime.

We solve the resulting saddle-point system using MINRES with a block-diagonal preconditioner
\[
  \mathcal{B} = \begin{pmatrix}
    B & 0 \\
    0 & M^{-1}
  \end{pmatrix},
\]
where $B$ is the auxiliary space preconditioner \eqref{eq:aux-precond} for the bilinear form \eqref{eq:a-beta} with $\beta = \frac{1}{2\mu}$, and $M$ is the mass matrix associated with the $L^2$ inner product on the displacement space $W_h$, which is block diagonal, and whose inverse can be computed efficiently directly.
This preconditioner can be studied in the operator preconditioning framework \cite{mardal_winther}; see also \cite{chen_precond,Pasciak2006}.

For this test case, we use the geometry shown in \Cref{fig:meshes}.
The domain is a structure obtained by applying a topology optimization procedure to a cantilever.
The coarse mesh of the domain consists of 5,480 triangles.
This mesh is refined twice uniformly to obtain a fine mesh of 87,680 triangles.
Zero-displacement boundary conditions are enforced at the left boundary, and downward-pointing traction boundary conditions with unit force are enforced on the right boundary.
Traction-free boundary conditions are enforced on the rest of the boundary.
Traction boundary conditions are enforced strongly by constraining the space $\Sigma_h$.
In order to ensure that the image under the auxiliary space transfer operators satisfies the homogeneous traction conditions, essential boundary conditions are enforced on the auxiliary spaces.
On the space $S_h$, the condition $s n = 0$ is enforced, and on the space $Q_h$ the condition $\nabla q = \mathrm{const.}$ is enforced, see e.g.\ \cite{Aznaran2026}.
No body force is applied.
We consider two different materials, corresponding to the regions indicated in \Cref{fig:meshes}.
In both materials, we set $\mu = 1$, and we choose $\lambda = \lambda_1$ in the first material, and $\lambda = \lambda_2$ in the second material.

We consider the performance of the preconditioner, varying $\lambda_1$ and $\lambda_2$ independently.
We again use multigrid V-cycles for the auxiliary space solvers.
We also weight the auxiliary $H^1$ norm's $L^2$ terms by the compliance tensor.
Direct solvers are used to solve the coarse-grid problems.
The results are shown in \Cref{tab:elasticity}.
We observe that the convergence is robust with respect to $\lambda$, and is insensitive to the contrast in $\lambda$ between the two materials.

\begin{table}
  \caption{MINRES iteration counts for the linear elasticity example with varying $\lambda$.}
  \label{tab:elasticity}
  \input{tables/elasticity_table.tex}
\end{table}

\section{Conclusions}
\label{sec:conclusions}

In this work, we have developed and analyzed auxiliary space preconditioners for symmetric-matrix-valued problems in $H(\dive)$.
These preconditioners use matrix-valued $H^1$-conforming and scalar $H^2$-conforming auxiliary spaces.
The preconditioners are applicable to a large range of symmetric-matrix-valued finite elements, including the Johnson--Mercier, Arnold--Douglas--Gupta, Arnold--Winther, Hu--Zhang, and Huang--Zhang--Zhou--Zhu elements.
Multigrid methods may be used as approximate auxiliary space solvers.
The condition number of the preconditioned system is shown to be bounded independent of the mesh size and parameter $\beta > 0$.
The properties of these preconditioners were corroborated by numerical experiments, demonstrating the $h$- and $\beta$-robustness of the method using the Johnson--Mercier, Arnold--Winther, and Hu--Zhang elements.
We additionally considered cases on unstructured meshes and with high coefficient contrast.
Finally, we used this preconditioner as a component in the block-diagonal operator preconditioning of a mixed elasticity system on a topology optimization cantilever beam problem.
The method is locking-free, and the convergence was shown to be robust with respect to the Poisson ratio.
Future work includes extending the analysis to heterogeneous materials and domains with nontrivial topology.

\section*{Acknowledgements}

A.C.\ was supported by an RTG Ph.D.\ fellowship under NSF \#2136228.
J.G.\ was partially supported by NSF \#2409900.
Computational resources used in this work were provided by the Oregon Regional Computing Accelerator (Orca), NSF \#2346732.

\printbibliography

\end{document}

%% file: doc_options.tex
\usepackage[utf8]{inputenc}
\usepackage{amsmath,amssymb,amsfonts,amsthm}
\usepackage{mathtools}
\usepackage[margin=1in]{geometry}
\usepackage[mathscr]{euscript}
\usepackage{graphicx}
\usepackage{xcolor}
\usepackage{tikz-cd}

\usepackage[giveninits,date=year,url=false,sortcites]{biblatex}
\numberwithin{equation}{section}
\mathtoolsset{showonlyrefs}

\usepackage[hidelinks]{hyperref}

\usepackage{cleveref}
\usepackage{aliascnt}

\newtheorem{thm}{Theorem}[section]

\newaliascnt{lemma}{thm}
\newaliascnt{defn}{thm}
\newaliascnt{rem}{thm}
\newaliascnt{prop}{thm}

\theoremstyle{definition}
\newtheorem{defn}[defn]{Definition}
\theoremstyle{plain}
\newtheorem{lemma}[lemma]{Lemma}

\theoremstyle{remark}
\newtheorem{rem}[rem]{Remark}

\usepackage{thm-restate}

\aliascntresetthe{lemma}
\aliascntresetthe{defn}
\aliascntresetthe{rem}
\aliascntresetthe{prop}

\crefname{lemma}{lemma}{lemmas}
\Crefname{lemma}{Lemma}{Lemmas}

\crefname{appendix}{appendix}{appendices}
\Crefname{appendix}{Appendix}{Appendices}

\crefname{defn}{definition}{definitions}
\Crefname{defn}{Definition}{Definitions}

\crefname{rem}{remark}{remarks}
\crefname{prop}{proposition}{propositions}
\Crefname{prop}{Proposition}{Propositions}
\Crefname{rem}{Remark}{Remarks}

%% file: macros.tex
\definecolor{WarningPink}{RGB}{255,0,255}
\definecolor{CommentOrange}{RGB}{255,127,0}

\newcommand{\mcl}[1]{\mathcal{#1}}

\newcommand{\bb}[1]{\mathbb{#1}}

\DeclarePairedDelimiter\cl{\{}{\}}

\DeclarePairedDelimiter\ab{\lvert}{\rvert}
\DeclarePairedDelimiterX{\norm}[1]{\lVert}{\rVert}{#1}

\newcommand{\R}{\mathbb{R}}
\newcommand{\V}{\mathbb{V}}

\renewcommand{\S}{\mathbb{S}}

\newcommand{\subs}{\subseteq}

\newcommand{\del}{\partial}

\newcommand{\veps}{\varepsilon}

\newcommand{\ul}[1]{\underline{#1}}

\newcommand{\sig}{\sigma}
\newcommand{\Th}{{\mcl{T}_h}}

\renewcommand{\P}{\mathbb{P}}

\newcommand{\Sig}{\Sigma}
\newcommand{\Sh}{\Sigma_h}

\DeclareMathOperator{\airy}{airy}
\DeclareMathOperator{\airys}{airy}

\DeclareMathOperator{\dive}{div}
\DeclareMathOperator{\dives}{div}

\DeclareMathOperator{\sskew}{sskw}

\DeclareMathOperator{\curl}{curl}

\DeclareMathOperator{\rot}{rot}
\DeclareMathOperator{\vecrot}{\ul{rot}}
\DeclareMathOperator{\vecdiv}{\ul{div}}

%% file: tables/multigrid_table.tex
\begin{tabular}{lr|cc|cc|S[table-format=6.0, group-separator={,}, group-minimum-digits=4]cc}
\toprule
& & \multicolumn{2}{c|}{exact inverse} & \multicolumn{2}{c|}{multigrid}\\
 & $n_x$ & $\kappa$ & iters & $\kappa$ & iters & {$\dim\Sigma_h$} & $\dim S_h/\dim\Sigma_h$ & $\dim Q_h/\dim\Sigma_h$ \\
\midrule\addlinespace[3pt]
\multirow{6}{*}{\rotatebox[origin=c]{90}{Johnson--Mercier}} & 4 & 3.61 & 15 & 3.61 & 15 & 320 & 0.23 & 0.41 \\
 & 8 & 4.69 & 18 & 4.70 & 18 & 1216 & 0.20 & 0.37 \\
 & 16 & 5.06 & 18 & 5.06 & 19 & 4736 & 0.18 & 0.35 \\
 & 32 & 5.15 & 18 & 5.14 & 19 & 18688 & 0.17 & 0.34 \\
 & 64 & 5.17 & 19 & 5.16 & 19 & 74240 & 0.17 & 0.34 \\
 & 128 & 5.17 & 19 & 5.17 & 19 & 295936 & 0.17 & 0.34 \\
\addlinespace[3pt]\midrule\addlinespace[3pt]
\multirow{6}{*}{\rotatebox[origin=c]{90}{Arnold--Winther}} & 4 & 3.49 & 15 & 3.49 & 15 & 395 & 0.19 & 0.52 \\
 & 8 & 4.51 & 17 & 4.52 & 17 & 1459 & 0.17 & 0.48 \\
 & 16 & 4.97 & 18 & 5.02 & 18 & 5603 & 0.15 & 0.45 \\
 & 32 & 5.08 & 18 & 5.16 & 18 & 21955 & 0.15 & 0.44 \\
 & 64 & 5.11 & 18 & 5.20 & 18 & 86915 & 0.15 & 0.43 \\
 & 128 & 5.12 & 18 & 5.21 & 19 & 345859 & 0.14 & 0.43 \\
\addlinespace[3pt]\midrule\addlinespace[3pt]
\multirow{6}{*}{\rotatebox[origin=c]{90}{Hu--Zhang}} & 4 & 3.49 & 15 & 3.49 & 15 & 587 & 0.13 & 0.35 \\
 & 8 & 4.51 & 17 & 4.52 & 17 & 2227 & 0.11 & 0.31 \\
 & 16 & 4.97 & 18 & 5.02 & 18 & 8675 & 0.10 & 0.29 \\
 & 32 & 5.08 & 18 & 5.16 & 18 & 34243 & 0.10 & 0.28 \\
 & 64 & 5.11 & 18 & 5.20 & 18 & 136067 & 0.09 & 0.28 \\
 & 128 & 5.12 & 18 & 5.21 & 18 & 542467 & 0.09 & 0.28 \\
\addlinespace[3pt]\bottomrule
\end{tabular}

%% file: tables/coeff_table.tex
\begin{tabular}{lr|cc|cc|cc|cc|cc}
\toprule
 & & \multicolumn{2}{c|}{$\beta = 10^{-6}$} & \multicolumn{2}{c|}{$\beta = 10^{-3}$} & \multicolumn{2}{c|}{$\beta = 1$} & \multicolumn{2}{c|}{$\beta = 10^{3}$} & \multicolumn{2}{c}{$\beta = 10^{6}$} \\
 & $n_x$ & $\kappa$ & iters & $\kappa$ & iters & $\kappa$ & iters & $\kappa$ & iters & $\kappa$ & iters \\
\midrule
\multirow{6}{*}{\rotatebox[origin=c]{90}{Johnson--Mercier}} & 4 & 3.62 & 14 & 3.62 & 14 & 3.61 & 15 & 7.08 & 23 & 7.47 & 24 \\
 & 8 & 4.72 & 18 & 4.72 & 18 & 4.70 & 18 & 6.20 & 22 & 8.45 & 26 \\
 & 16 & 5.07 & 19 & 5.07 & 19 & 5.06 & 19 & 4.83 & 19 & 8.79 & 26 \\
 & 32 & 5.15 & 19 & 5.15 & 19 & 5.14 & 19 & 4.46 & 18 & 8.89 & 26 \\
 & 64 & 5.16 & 19 & 5.16 & 19 & 5.16 & 19 & 4.78 & 18 & 8.88 & 26 \\
 & 128 & 5.17 & 19 & 5.17 & 19 & 5.17 & 19 & 5.04 & 18 & 8.31 & 25 \\
\midrule
\multirow{6}{*}{\rotatebox[origin=c]{90}{Arnold--Winther}} & 4 & 3.51 & 15 & 3.51 & 15 & 3.49 & 15 & 5.93 & 21 & 8.00 & 25 \\
 & 8 & 4.56 & 17 & 4.56 & 17 & 4.52 & 17 & 5.00 & 20 & 8.15 & 25 \\
 & 16 & 5.04 & 18 & 5.04 & 18 & 5.02 & 18 & 4.33 & 18 & 8.16 & 25 \\
 & 32 & 5.17 & 18 & 5.17 & 18 & 5.16 & 18 & 4.17 & 17 & 7.92 & 25 \\
 & 64 & 5.20 & 18 & 5.20 & 18 & 5.20 & 18 & 4.52 & 17 & 7.25 & 24 \\
 & 128 & 5.21 & 19 & 5.21 & 19 & 5.21 & 19 & 4.89 & 18 & 6.34 & 22 \\
\midrule
\multirow{6}{*}{\rotatebox[origin=c]{90}{Hu--Zhang}} & 4 & 3.51 & 15 & 3.51 & 15 & 3.49 & 15 & 6.50 & 22 & 8.28 & 25 \\
 & 8 & 4.56 & 17 & 4.56 & 17 & 4.52 & 17 & 5.49 & 20 & 8.24 & 26 \\
 & 16 & 5.04 & 18 & 5.04 & 18 & 5.02 & 18 & 4.32 & 18 & 8.10 & 25 \\
 & 32 & 5.17 & 18 & 5.17 & 18 & 5.16 & 18 & 4.17 & 17 & 7.73 & 25 \\
 & 64 & 5.20 & 18 & 5.20 & 18 & 5.20 & 18 & 4.52 & 17 & 7.31 & 24 \\
 & 128 & 5.21 & 18 & 5.21 & 18 & 5.21 & 18 & 4.89 & 18 & 6.72 & 23 \\
\bottomrule
\end{tabular}

%% file: tables/disc_table.tex
\begin{tabular}{lc|ccc}
\toprule
\multicolumn{1}{c}{$\Sigma_h$} & $\dim\Sigma_h$ & $\beta_2$ & $\kappa$ & PCG iters \\
\midrule
\multirow{5}{*}{Johnson--Mercier} & \multirow{5}{*}{\num[group-separator={,}]{159360}} & $10^{-6}$ & 10.30 & 24 \\
 &  & $10^{-3}$ & 10.30 & 24 \\
 &  & $1$ & 10.30 & 24 \\
 &  & $10^{3}$ & 10.30 & 24 \\
 &  & $10^{6}$ & 19.87 & 36 \\
\midrule
\multirow{5}{*}{Arnold--Winther} & \multirow{5}{*}{\num[group-separator={,}]{186147}} & $10^{-6}$ & 5.49 & 18 \\
 &  & $10^{-3}$ & 5.49 & 18 \\
 &  & $1$ & 5.49 & 18 \\
 &  & $10^{3}$ & 9.34 & 23 \\
 &  & $10^{6}$ & 20.45 & 36 \\
\midrule
\multirow{5}{*}{Hu--Zhang} & \multirow{5}{*}{\num[group-separator={,}]{292131}} & $10^{-6}$ & 5.49 & 18 \\
 &  & $10^{-3}$ & 5.49 & 18 \\
 &  & $1$ & 5.49 & 18 \\
 &  & $10^{3}$ & 9.34 & 23 \\
 &  & $10^{6}$ & 20.63 & 36 \\
\bottomrule
\end{tabular}

%% file: tables/elasticity_table.tex
\begin{tabular}{cc|ccc}
\toprule
 & & \multicolumn{3}{c}{MINRES iterations} \\
$\lambda_1$ & $\lambda_2$ & Johnson--Mercier & Arnold--Winther & Hu--Zhang \\
\midrule
$1$ & $1$ & 270 & 258 & 256 \\
$1$ & $10^{3}$ & 270 & 259 & 256 \\
$1$ & $10^{6}$ & 270 & 259 & 256 \\
\midrule
$10^{3}$ & $1$ & 283 & 271 & 268 \\
$10^{3}$ & $10^{3}$ & 279 & 265 & 263 \\
$10^{3}$ & $10^{6}$ & 279 & 265 & 263 \\
\midrule
$10^{6}$ & $1$ & 283 & 271 & 268 \\
$10^{6}$ & $10^{3}$ & 279 & 265 & 263 \\
$10^{6}$ & $10^{6}$ & 279 & 265 & 263 \\
\bottomrule
\end{tabular}